\documentclass[11pt,a4paper]{article}
\usepackage{fontspec}
\usepackage{amsmath,amssymb,amsthm,booktabs,array,longtable}
\usepackage[margin=27mm]{geometry}
\usepackage[colorlinks=true,linkcolor=blue,citecolor=blue,urlcolor=blue,pdfauthor={Xiangle Chen},pdftitle={Knuth's Arborescence Problem: Listing Trees One Arc Change at a Time}]{hyperref}
\newtheorem{theorem}{Theorem}
\title{Knuth's Arborescence Problem: Listing Trees One Arc Change at a Time}
\newcommand{\ArticleAuthorName}{Xiangle Chen}
\newcommand{\ArticleAffiliation}{Tsinghua University}
\newcommand{\ArticleEmail}{chenxiangle25@mails.tsinghua.edu.cn}
\author{\ArticleAuthorName\\[2pt]\small\ArticleAffiliation\\[2pt]\small\texttt{\ArticleEmail}}
\date{12 December 2026}
\begin{document}
\maketitle
\begin{abstract}
Let $G$ be a finite directed multigraph with distinctly labelled arcs and a root $r$, and suppose that $G$ has a spanning out-arborescence rooted at $r$. We prove that the rooted spanning out-arborescences of $G$ admit a pivot Gray code whose first tree contains any prescribed simple directed path starting at $r$. Consecutive trees differ in the chosen incoming arc of exactly one nonroot vertex, and parallel arcs are distinguished by their labels. The proof cuts at a root arc and splices a deletion order with an auxiliary order of a rerooted graph. The existence theorem is formalized in Lean~4.19; Part~II gives the complexity analysis.
\end{abstract}

\noindent\textbf{Disclosure.}
GPT-6.3 Astra assisted with the research, and Claude Opus 5.5 helped draft the English manuscript. The existence theorem was formalized in Lean~4.19.

\section*{Introduction and main theorem}
An out-arborescence rooted at $r$ assigns one incoming parent arc to every nonroot vertex and has a directed path from $r$ to every vertex. Fixing the root, let $\mathcal F(G)$ denote the graph whose vertices are these arborescences and whose edges join trees that differ in the incoming arc of exactly one vertex. A pivot Gray code, in the sense of Knuth's question \cite{knuth}, is a Hamilton path of $\mathcal F(G)$; it is not required to be a cycle. Bonamy et al.\ \cite[Theorem~14]{bonamy} prove existence when the undirected support of $G-r$ is a clique, a case that includes tournaments. Liu and Wong \cite{liu-wong} give constant-amortized-time pivot Gray codes for complete and split symmetric digraphs and for proper interval symmetric digraphs rooted at the leftmost interval. Their arcs point toward the root, so reversing the arcs gives the same one-parent transition rule used here. Separately, Gawrychowski and Knapik \cite{gawrychowski-knapik} give an optimal-output-time enumeration for general directed graphs, but their consecutive trees may differ in several arcs at once rather than in a single same-head exchange. The result proved here concerns the stronger one-parent transition restriction and the prescribed first tree. The existence statement itself makes no claim about the time required to produce the list; the separate analysis in Part~II addresses that question for the same transition rule.

\begin{theorem}
Let $G$ be a finite directed multigraph with distinctly labelled arcs, let $r$ be a vertex for which a spanning out-arborescence rooted at $r$ exists, and let $P$ be a simple directed path starting at $r$, possibly the empty path at $r$. Then the spanning out-arborescences of $G$ rooted at $r$ can be listed, each exactly once, so that the first tree contains $P$ and every two consecutive trees differ in the incoming arc of exactly one nonroot vertex.
\end{theorem}

Only the first tree is required to contain $P$; later trees need not contain it, and the theorem does not prescribe an arbitrary branching tree in place of the path $P$. Nor can the first tree be chosen arbitrarily. Consider vertices $r,a,b$ with the two root arcs $r\to a,r\to b$ and both arcs between $a$ and $b$. In coordinates $(a,b)$, the three rooted trees have parent choices
\[
  (r,a),\qquad (r,r),\qquad (b,r).
\]
Thus the tree using both root arcs is $(r,r)$, the middle vertex of the three-vertex flip path, and it cannot be the first tree of a Hamilton path. The fourth candidate, $(b,a)$, forms a directed two-cycle. In the acyclic case each nonroot head may independently choose any incoming arc, so a reflected mixed-radix traversal suffices. The proof below has to handle general cyclic graphs.

\paragraph{Proof roadmap.}
The central difficulty is that Hamilton orders of smaller flip graphs need not have endpoints that can be joined without losing the prescribed first tree. We first describe how to split the tree set at an arc leaving the root, how to form the two copies of a row, and how to reroot the remaining trees. We then determine which endpoints of the two orders are compatible with a prescribed start. Two obstructions account for the later case distinctions: a cut vertex can restrict where a traversal may pass, and parity through doubled states can restrict which copy can serve as the start. Reference paths and reference cycles let the induction choose endpoints that avoid these obstructions. The four-vertex bad-seam example below shows why the existence of a legal adjacency between the two parts is not by itself enough.

\paragraph{Formal verification.}
The accompanying Lean~4.19 development formalizes the existence statement. The \href{https://github.com/critno/arborescence-gray-code-lean/tree/13eb987c4085cddf004b6a5a51aacb6daac4d592}{Lean source and reproduction instructions} are available at a fixed revision. In its explicit version, the vertices and arc labels are finite types, and the parent assignment at every nonroot vertex selects a label whose head is that vertex. Validity means that repeatedly following parent arcs reaches $r$. The formal statement checks that the first tree contains the prescribed path, that all trees occur, that none is repeated, and that consecutive trees differ at one head. Its dependency audit uses only the standard Lean axioms \texttt{propext}, \texttt{Classical.choice}, and \texttt{Quot.sound}.
\part*{I. A prescribed-start Hamilton path}
\section*{1. Basic properties and cut-vertex structure}

In a tree $T$, replacing the parent arc at $y$ by an arc $x\to y$ is legal exactly when the root-to-$x$ path in $T$ avoids $y$. Every out-tree containing the root extends to a spanning out-tree by adding vertices one at a time: as long as some vertex is unreached, an arc from the reached set to an unreached vertex exists. Consequently, an arc $x\to y$ occurs in some rooted spanning tree exactly when $G$ has a root-to-$x$ path avoiding $y$. Call such an arc usable. An arc that belongs to every rooted spanning tree is forced.

Given two rooted trees $T$ and $T'$, install the parent arcs of $T'$ in parent-before-child order, skipping the heads at which the chosen parent arc is unchanged. Each installation is legal because the path to the new parent already agrees with $T'$. The resulting path in the flip graph has length equal to the number of heads at which $T$ and $T'$ differ, and it preserves every arc common to the two trees. In particular, if some coordinates are fixed, the nonempty set of trees satisfying those choices induces a connected subgraph. If a head $h$ has three usable incoming arcs, first delete $h$ and choose a rooted tree on the vertices reachable from the root; that tree contains the three tails. Add $h$ using one of the three arcs and extend to a spanning tree. Changing the parent of $h$ between these three choices produces a triangle.

Loops, arcs entering the root, and unusable arcs may be deleted. Forced arcs may be contracted while the labels of all surviving arcs are retained: a contracted head cannot receive another arc, and projected loops are deleted. Every contracted component is an out-tree with a unique component root. An arc outside the component can enter it only at that root, while outgoing arcs keep their original tails and labels. A simple rooted path in the contracted graph lifts by following forced arcs from each component root to the original tail of its prescribed outgoing arc; in the final component it can end at the prescribed original vertex. The flip graph is unchanged up to isomorphism, and the projected prescribed path $P$ remains simple and lifts back to $P$. Conversely, subdividing an arc once leaves the flip graph unchanged because the incoming arc at the new vertex is forced. If an arc is given a parallel copy, expand each maximal consecutive run of trees using it into two copies per row, with the orders old--new and new--old alternating along successive rows. The edges at the run boundaries change only that head, so the first copy is not constrained by a preceding boundary. Thus parallel copies may first be removed and the prescribed endpoint restored afterwards.

A vertex $w$ \emph{dominates} $x$ if every root-to-$x$ path passes through $w$. The set $D(w)$ of vertices dominated by $w$ can receive an arc from outside only at $w$. Every tree restricts to a tree rooted at $w$ on $D(w)$ and induces an outer tree after $D(w)$ is contracted to $w$. These two choices are independent because the inner tree can reach the original tail of each outgoing arc at $w$. The sets of changing head coordinates in the two factors are disjoint, so the flip graph is the Cartesian product of the two factor flip graphs. Once $P$ leaves $D(w)$ it cannot return, and therefore $P$ prescribes at most one rooted path in each factor. Hamilton paths in the two factors combine into a Hamilton path of the product by traversing successive layers in alternating directions; the first vertex of the product path is the pair of prescribed first vertices.

\subsection*{Cut-vertex lemma}

If $T$ is a cut vertex of $F(G)$, then $F(G)-T$ has exactly two components. Delete all unusable arcs of $G$ and contract all forced arcs. The image of $T$ then consists of two nonempty directed chains issuing from the root. The tree arcs along each chain are its default arcs. Every other arc either runs backward along one of the chains or crosses from the terminal vertex of the opposite chain. In each component exactly one chain deviates from its default arcs, and the two components correspond to the two different chains.

To prove this, consider two legal single changes of $T$ at different heads that cannot be performed simultaneously. The directed cycle created by performing both must use both new arcs. Hence the two heads are incomparable in the ancestor order of $T$, and the tail of each new arc lies in the subtree of the other head. If the two changes can be performed simultaneously, the state containing both changes joins the two neighbors without passing through $T$. Changes at the same head yield adjacent neighbors. Therefore single changes belonging to different components of $F(G)-T$ must satisfy the mutual-subtree condition just described. There cannot be a third component, because the tail of a change in that component would have to belong to two disjoint subtrees.

Say that a head $h$ changes on one side if some tree on that side differs from $T$ at $h$. In such a tree, follow the root-to-$h$ path until it first enters the subtree of $h$ in $T$, and let $t\to g$ be the entering arc. This arc is not in $T$ and can be flipped directly into $T$. The resulting neighbor lies on the same side: the set of rows with that arc fixed is connected and avoids $T$. Now $h$ is an ancestor of $g$, possibly with $h=g$, and $t$ lies outside the subtree of $h$. For any legal single change $y\to j$ on the opposite side, the mutual-subtree condition places $y$ in the subtree of $g$ and $t$ in the subtree of $j$. Thus $h$ is an ancestor of $y$ and is incomparable with $j$. Applying the argument on both sides shows that if $h$ were an ancestor of a changing head on the opposite side, it would also be an ancestor of the corresponding direct-change head, a contradiction. Finally, on each side all changing heads are ancestors of the tail of any fixed direct change on the opposite side. They therefore lie on one ancestor chain, while changing heads on opposite sides are pairwise incomparable.

Contract every head that never changes. Only the two chains remain. A nondefault arc that cannot be flipped directly into $T$ is a backward arc on its own chain. If it can be flipped in, its tail is a descendant of every changing head on the opposite side and hence is the terminal vertex of that chain. Both chains cannot deviate from their defaults simultaneously: their last deviating vertices would each have to take a parent at the end of the opposite chain, creating a cycle. We also obtain the following consequence. Every vertex of either chain is reachable from the terminal vertex of the opposite chain by nondefault arcs: tracing alternative parents backward either reaches that terminal vertex directly or moves strictly later along the current chain.

\section*{2. Decomposition at a root arc}

Delete all loops and arcs entering the root. Choose a root arc $e=r\to v$ and put $D=G-e$. Suppose that a Hamilton path $Q=q_1,\dots,q_n$ of $F(D)$ is given. Let $f=z\to v$ be the incoming arc at $v$ in the last tree. Let $L$ be the subgraph of $F(D)$ induced by the trees using $f$. We call the vertices of $L$ rows. Each row $T$ has its original copy $T^1$ and a copy $T^0$ obtained by replacing $f$ with $e$. These copies and their edges form $L\square K_2$, a two-copy ladder over $L$. The edges between the two copies of a single row are rungs. Trees of $Q$ that do not use $f$ have only one copy and are called single states.

The remaining rooted trees are precisely those using $e$ and having $z$ in the subtree of $v$. To construct the rerooted graph $H$, designate $v$ as root, delete all arcs entering $v$, and add the single arc $z\to r$. At the level of trees, this replaces $e$ by $z\to r$. Replacing $z\to r$ by $e$ gives the inverse operation, because $z\to r$ is forced in $H$. Flips in this auxiliary part act on the same original head coordinates. If $z=r$, only a parallel copy is introduced and there is no $H$ part. Throughout, if the root of an auxiliary digraph cannot reach all its vertices, its tree set is taken to be empty.

We now introduce compatibility between the two parts. An endpoint of a Hamilton path of $F(H)$, when mapped back to $G$, is compatible with a row $X^0$ if it differs from $X^0$ in the incoming arc of exactly one head. The joining edge between that endpoint and $X^0$ is called a seam. Compatibility therefore includes both the existence of a legal one-flip attachment and the choice of an endpoint that can be attached without disturbing the prescribed first tree.

\paragraph{The seam.}
Suppose that $H$ has a tree and that the smaller graphs satisfy the prescribed-start assertion $A$. We can choose a Hamilton path of $F(H)$ with an endpoint compatible with some row $X^0$; moreover, $X$ can be required to retain any prescribed root-to-$z$ path $B$ that occurs in $L$. To see this, choose a simple $v$-to-$z$ path in $H$, and let $j$ be its first vertex on $B$. This chosen path cannot pass through $r$ before reaching $z$, and $B$ avoids $v$. In $H$, prescribe the simple path that follows the chosen path from $v$ to $j$, then follows $B$ to $z$, takes $z\to r$, and finally follows $B$ to the predecessor $t$ of $j$. Property $A$ supplies an endpoint tree containing this prescribed path. After mapping the endpoint back to $G$, install $t\to j$. This moves $z$ out of the subtree of $v$ and produces $X^0$; the seam changes only $j$. Replacing $e$ by $f$ then yields the row $X$, which retains $B$.

\paragraph{Why a legal seam is not sufficient.}
Take four vertices $r,z,v,a$ and the arcs
\[
  rz,\ az,\ vz,\ zv,\ rv,\ av,\ va,\ ra,
\]
where $xy$ denotes the arc $x\to y$. Name a tree by listing its parent vertices at $z,v,a$, in that order. The prescribed path $r\to z\to v\to a$ fixes the first tree to be $rzv$. Delete $e=rv$ and use $f=zv$ for the two-copy construction. The old trees and their copies, followed by the three missing trees, can be traversed as follows:
\[
\underbrace{rzv\to rzr\to rar\to var\to aar\to azr
 \to arr\to rrr\to rrv}_{\text{old trees and copies}}
 \;\Big|\;
\underbrace{arv\to vrv\to vrr}_{\text{missing trees}}.
\]
Every step, including the step across the separator, changes the parent of exactly one head. There is another legal seam, $rrr\to vrr$, joining an old-or-copy state to the other endpoint of the missing path. However, within the first group, $rrv$ has only the two neighbors $rzv$ and $rrr$. Therefore any traversal of the first group that starts at $rzv$, finishes at $rrr$, and visits $rrv$ must contain the segment $rzv\to rrv\to rrr$ and misses the other six states of that group. Thus an edge between the two parts is not enough: the endpoint on the old-copy side must also be compatible with the prescribed start. This is why the proof must select the seam and the endpoint together rather than merely check that some cross-edge exists.

\subsection*{Segment-splicing lemma}

Write $S_1,\dots,S_k$ for the maximal consecutive segments of $Q$ lying in $L$, with $q_n$ in the last segment. Each segment is a path of rows. Consecutive segments are separated by a nonempty stretch of single states. The first and last single states in such a stretch can attach to either copy of the neighboring row, because the original step into or out of $L$ changes only $v$. If $q_1\notin L$, the initial single-state stretch has the same freedom. Given a seam $X^0$, there is a path through both copies of every row and through all single states, ending at $X^0$ and starting at $q_1$, possibly at its copy $0$ if $q_1\in L$. If $H$ is empty, the endpoint need not be specified: snake through each segment row by row along the rungs, choosing either first copy. Henceforth, in the prescribed-endpoint discussion, assume that $H$ is nonempty.

Suppose now that $Y=q_1\in L$ and put $S=S_1$. If $X\notin S$, or if $L$ contains a simple even-length $Y$--$X$ path (including the zero-length path when $X=Y$), then the start can be chosen to be $Y^1$. More generally, allow the start to be any $Z^1$ with $Z$ in a row set $W$ containing $Y$. If $Y$ has a neighbor in $W$ but the splice is nevertheless impossible, then that neighbor is unique and equals $X$. In that case $X$ is a cut vertex of $L$ separating $Y$ from $q_n$; when $k\ge2$, necessarily $q_n\notin W$. Finally, if $k\ge2$ and merely requiring the start $Y^1$ makes the splice impossible, then some cut vertex of $L$ separates $Y$ from $q_n$.
\section*{3. Proof of the segment-splicing lemma}

We begin with the two-copy ladder over an ordinary path of rows. Given distinct rows $i$ and $j$, the entire ladder admits a traversal from a prescribed copy of $i$ to a copy of $j$. The terminal copies are opposite when the row distance is even and equal when it is odd. For $i<j$, traverse around the left end from $i$ to its other copy, switch copies at each successive row, and finally traverse around the right end from $j$ to its other copy. Both terminal rungs are used. If $i=j$ is a boundary row, go around the whole interval to reach the other copy; in the case of a single row, simply cross its rung.

\subsection*{Reserving the return route}

The immediate goal is to reach $X^0$ after covering both copies of every row and all single states. Contract each segment $S_i$ to one vertex of $L$ and choose a simple path from the last segment to the segment containing $X$. For every link of this path, choose an original inter-row edge. Inside each visited segment, connect entry to exit by a consecutive interval, using $q_n$ and $X$ as the initial and final endpoints. The result is a simple $q_n$--$X$ path in $L$ whose intersection with every visited segment is a single consecutive interval. Reserve copy $0$ of every row on this path. Now traverse $Q$ forwards, using only copy $1$ inside every reserved interval and crossing the rung of every other row so that both copies are used and the active side switches. The single-state connectors allow the initial copy to be selected independently in each segment. Starting from $q_n^1$, cross its rung to $q_n^0$ and follow the reserved path to $X^0$. This argument also covers the case in which the return route consists of a single row, and it proves the assertion when no initial copy is prescribed.

\subsection*{A single track switch}

It can happen that the reserved route enters and leaves an intermediate segment $S_h$, where $1<h<k$, in different copies. For the two visits to this segment, leave two gaps in the path under construction; specify only the entry and exit of each visit, and allow either chronological order. One visit follows $Q$ forwards. Number the rows of this visit $1,\ldots,p$ in the order actually taken, leaving its entry and exit copies free for the moment. The other visit follows the reserved interval. In the direction actually taken on that visit, denote its entry by copy $\alpha$ of row $i$ and its exit by copy $1-\alpha$ of row $j$.

Join the two entries and join the two exits, then reverse the whole portion of the trip lying between the two visits. More explicitly, replace
\[
  A\text{--gap--}B\cdots C\text{--gap--}D
\]
by a route from $A$ to $C$ joining the entries, the reverse of the route from $C$ to $B$, and a route from $B$ to $D$ joining the exits. If the exit is the endpoint of the entire path, the piece $D$ is unnecessary. Locally, it is therefore enough to cover the segment by two disjoint paths: one from row $1$ to copy $\alpha$ of row $i$, and one from row $p$ to copy $1-\alpha$ of row $j$. If $i<j$, split anywhere between $i$ and $j$ and use an ordinary ladder traversal on each side. If $i\ge j$, use one straight track for each copy of $[j,i]$ and attach the remaining end intervals by separate snake traversals. A path consisting of a single vertex is allowed. The single-state connectors outside the segment permit the necessary choice of copies, and reversing a path preserves adjacency.

If $X\notin S$ and the reserved route avoids $S$, the initial copy can plainly be chosen. Otherwise, the segment containing $X$ is not the last segment, since if it were last we could reserve entirely inside that segment. Choose the reserved copy in $S$ so that the start $Y^1$ is permitted, and keep that copy as far as the segment containing $X$. If the prescribed copy of $X$ can be reached only by changing copies, perform the track switch there. Hence we need consider only $X\in S$ below. If $X=Y$, the ordinary construction that reserves copy $0$ already starts at $Y^1$.

\subsection*{Two disjoint paths and a separating row}

Number the rows of $S$ by $1,\ldots,m$, with $Y$ in row $1$ and $X$ in row $b$, where $1<b\le m$. If $k\ge2$, contract every segment other than $S$ in $L$; denote the resulting graph by $J$, and denote the image of the last segment by $N$. If $J$ contains two vertex-disjoint paths from $\{1,b\}$ to $\{m,N\}$, with either pairing and allowing paths of length zero, then the splice can begin at $Y^1$ and end at $X^0$.

Indeed, start at $Y^1$ and $X^0$ and follow the two paths, crossing the rung at every row of $S$ and remaining in the same copy between rows. At a contracted outer segment, use one copy of the interval joining entry to exit; at $N$, use that copy through $q_n$. Insert every maximal unused interval of $S$ at the rung of the preceding used row, travelling out in one copy and returning in the other. Such a preceding row always exists because row $1$ is used. Then continue from $m$ along $Q$ through the single-state connectors. In an outer segment containing an occupied interval, use only the other copy of that interval, and cross the rungs of all unoccupied rows. At the remaining copy of $q_n$, cross the rung to join the other path. This connects the two starting paths.

If no such disjoint paths exist, the vertex form of Menger's theorem yields a vertex whose deletion separates the two sets. Appending one new endpoint adjacent to each set before applying the ordinary theorem also covers the case in which the two sets overlap. The separator lies in $S$, because $S$ itself contains a path from $1$ to $m$. Write $t$ for its row. The row path from $b$ to $m$ inside $S$ gives $b\le t\le m$. Every outer segment remains intact, so this row also separates $Y$ from $q_n$ in $L$. This proves the final separation assertion of the splicing lemma. If $k=1$, set $t=m$ in the arguments below, omit all operations involving outer segments, and leave the rung at $t$ unchanged wherever we speak of replacing it.

\subsection*{Inserting the later rows at row $t$}

For $k\ge2$, let $C_0$ be the component of $L-S$ containing the last segment. It has a neighbor in $S$; choose such a row $a$. Then $a\ge t$. Inside $C_0$, contract the segments, choose a simple path from the last segment to this attachment, and expand it into a reserved path from $q_n$ to $a$. The original reservation construction then gives a detour that starts at $m$, follows the single-state connectors and all later segments of $Q$ to $q_n$, and returns to $a$. The initial copy at $m$ is free, while the arrival copy at $a$ is fixed by the reservation. These choices are independent; if $m=a$, the two copies used are opposite.

Use this detour to replace the rung at row $t$. Start at one copy of $t$ and travel straight to the same copy of $a$. Snake through both copies of rows $a+1,\ldots,m$, take the detour from $m$ to the other copy of $a$, and travel straight back to the other copy of $t$. Empty intervals are omitted. If intervals in other outer components also have to be reserved, leave the specified copy of those intervals unused, by the same rule, while traversing the later segments of $Q$.

\subsection*{Even-length paths}

Take a simple even-length $Y$--$X$ path in $L$. Its intersection with $S$ can use only rows in $[1,t]$, and it cannot visit $C_0$, because doing so would require passing through $t$ twice. If the entire path lies in $S$, cross the rung at each of its rows. The even number of inter-row edges makes copy $1$ at the start correspond to copy $0$ at the end. As above, insert each maximal unused interval of $[1,t]$ at the rung of its preceding used row. The resulting traversal still uses the rung at $t$: if $t$ lies in the unused final interval, its rung is at the far end of that excursion. Finally, replace that rung as in the preceding paragraph. In particular, in the single-segment case a row path of length $d$ produces $d+1$ switches between copies, and inserting unused intervals does not change this count. With final copy $0$ fixed, the first copy can be $1$ when $d$ is even and $0$ when $d$ is odd.

If the chosen path visits other components of $L-S$, compress its stretch from the first entry into a given component to the last exit from that component into a chord joining two rows of $S$, and then continue with the remaining components. The resulting path still contains at least one such chord and uses each component at most once. Each compression step replaces a portion between two distinct rows of $S$ by a new chord, even when earlier chords are removed. To expand a chord, contract the segments in its component, choose a simple path, and lift it so that each segment is used in one consecutive interval. Reserve one copy of these intervals and cover the other copy during the detour at row $t$. Inside $S$, cross the rungs of the used rows and insert unused intervals as before. If the compressed path has the wrong parity, make the endpoint copies of one chord different while keeping the endpoint copies of every other chord unchanged. The segments on this chord are neither the first nor the last, so one track switch in any of them suffices. The switch reverses only the intervening portion. Traversing another chord in reverse, even if only one of its visits is reversed, does not affect coverage. Thus any $Y$--$X$ path using such a chord in the indicated prefix suffices, regardless of its original parity.

\subsection*{Allowing a different start}

Suppose the splice is still impossible. Then $b$ is even, since otherwise the first segment contains an even-length row path. Assume that $Y$ has a neighbor $Z\ne X$ in $W$. First suppose $Z\in S$. Its row $j$ satisfies $j\le t$, since otherwise it bypasses the separator. If $j$ is odd, taking the edge from $1$ to $j$ and then following $S$ to $b$ gives an even-length path. If $j$ is even, the ordinary ladder on $[1,t]$ can be traversed from $Z^1$ to $X^0$ using the rung at $t$; replace that rung as above.

If $Z\notin S$, its adjacency to $Y$ places it outside $C_0$. Start at $Y^0$ and traverse the ordinary ladder on $[1,t]$ to $X^0$, replacing the rung at $t$ by the detour. The segment containing $Z$ does not participate in the reservation, so the copies of $Z$ can occur in the order $Z^1,Z^0$. Reverse the part of this path from $Y^0$ to $Z^1$ and join $Y^0$ to $Z^0$ instead. The resulting path starts at $Z^1$.

Therefore, if $Y$ has a neighbor in $W$, that neighbor can only be $X$. It remains to show that $X$ is a cut vertex. If $b=t$ and $k\ge2$, the separation assertion already establishes this. If $b=t$ and $k=1$, then $X$ is a boundary row, and the whole ladder can be traversed from $X^1$ to $X^0$. Suppose now that $b<t$. If $L-X$ still contains a path from $Y$ to row $t$, its first passage from the left of $b$ to the right yields either an edge between rows $i<b<j\le t$ or an outer component joining two such rows. In the latter case we have a chord whose parity effect can be chosen as above. In the former case, if $i$ and $j$ have the same parity, follow $S$ from $1$ to $i$, cross to $j$, and follow $S$ backwards to $b$ to obtain an even-length path. Otherwise, $[i,j]$ together with the extra edge forms an even cycle. Give successive cycle edges alternating copies and use all rungs to form a cycle that traverses both copies of every row on the cycle. Using the rungs at $i$ and $j$, make excursions through the remaining left and right intervals in $[1,t]$, and replace the rung at $t$ as needed. Deleting the rung at $b$ then yields a path from $X^1$ to $X^0$.

Hence no such bypass exists, and $X$ separates $Y$ from $q_n$. If $k\ge2$ and $q_n\in W$, start at $X^0$, traverse the ordinary ladder on all of $S$ to a copy of $m$, and then snake through the remaining segments of $Q$, choosing the copy in which the final segment is entered so that the path ends at $q_n^1$. Reverse this path to obtain the desired splice. This completes the proof of the segment-splicing lemma.

\section*{4. Reference arcs at indegree two}
Choose one reference incoming arc at every nonroot vertex, with distinct reference tails and no loops. The reference arcs form a root-starting path $R$ together with disjoint directed cycles covering all remaining vertices. The path may consist of the root alone. A tree is called optimal if it contains $R$ and omits exactly one arc of each reference cycle. Reference arcs need not be usable.

\paragraph{Reference-arc lemma.} Suppose that every nonroot indegree is at most two. Then, for every nonempty suffix $S$ of $R$, the flip graph has a Hamilton path with an optimal endpoint $Y$ in which the subtree rooted at the first vertex of $S$ contains every cycle vertex reachable from $S$ after the vertices of $R$ preceding $S$ are deleted. For $S=R$, the additional condition is vacuous.

We prove this by induction on the number of vertices plus arcs. The one-vertex case is immediate. If the root emits only the first arc of $R$, contract that arc, delete all arcs entering the new root, and retain parallel labels. Shorten $R$ accordingly. If $S$ began at the old second vertex, every other vertex lies below that vertex after expansion. Otherwise, choose a nonreference root arc $e=r\to v$, and let $f=z\to v$ be the reference arc at $v$. If $z=r$, delete the parallel copy and lift the inductive ordering. For $z\ne r$, use the root-arc decomposition. If $D=G-e$ has a tree, induction gives its optimal endpoint $Y$ with the required suffix property. For a proper suffix, $r$ is excluded, so deleting $e$ changes no reachability from $S$. Only $f$ remains at $v$, producing a single doubled segment.

If $H$ is empty, begin a snake traversal on the original side at $Y$. Otherwise, use $z\to r$ in place of $f$ in the reference set of $H$. This is a smaller indegree-two instance. When $D$ is nonempty, an auxiliary endpoint joined to any optimal row $X^0$ suffices: encode the nonreference choices in $D$ as ones. Any two optimal rows contain the same number of ones, so their Hamming distance is even. A shortest flip path realizes that distance, and the even-path splice starts at $Y^1$. Only $Y$ needs the suffix property.

If $v$ lies on $R$, then $R$ extends to a tree in $D$. In $H$, the suffix beginning at $v$ is the new reference path, while the old prefix through $z$ together with $z\to r$ forms a reference cycle. Induction without a suffix restriction gives an optimal auxiliary endpoint. Map it back and restore the unique missing arc of the new cycle. Its head cannot be $r$, because $z\to r$ is forced in $H$. The remaining cycle arcs connect $r$ to the tail of the missing arc, and restoring that arc moves $z$ outside the subtree of $v$. Restoring $f$ projects the endpoint to the desired optimal row.

If $v$ lies on a reference cycle $C$, the new reference path follows $C$ from $v$ through $z$, then takes $z\to r$, and then follows $R$. When $D$ is nonempty, take a path in $D$ from $R$ to its first entry into $C$, and let $t\to j$ be its last arc. Here $j\ne v$, since only $f$ enters $v$. Apply induction in $H$ with suffix $R$. The part of the entry path that reaches $t$ avoids $C$; the suffix condition, or membership of $t$ in $R$, places $t$ at or below $r$. Map back and insert $t\to j$. This moves the part from $j$ to $z$ outside the subtree of $v$, and the projection omits only the reference arc into $j$ on $C$.

If $D$ has no tree, only the auxiliary part remains: a state with $z$ outside the subtree of $v$ could be changed to use $f$. This can occur only when $v$ lies on $C$. For a proper suffix $S$, reaching $C$ from $S$ while avoiding the earlier part of $R$ would give a route in $D$ to $v$ around the cycle, making the deleted root arc unnecessary for reachability. Therefore paths from $S$ to other reference cycles avoid $C$ and remain valid in $H$. Apply induction with the same suffix, or with no restriction when $S=R$, and map back by replacing $z\to r$ with $e$. On $C$, only $f$ is missing.

\section*{5. A parity lemma for a path and one cycle}
Suppose that $G$ is a minimum counterexample to the prescribed-start assertion $A$, measured by the number of vertices plus arcs. In this section, \emph{smaller} means strictly smaller than $G$, and a second induction is carried out within the class of smaller graphs. In particular, $A$ may be invoked there. In the root-arc decomposition, the deletion graph loses one arc, while the auxiliary graph loses at least two incoming arcs in exchange for one.

\paragraph{Parity lemma.} Let a smaller root-reachable graph $J$ be covered by a root-starting reference path $R$ and a disjoint directed cycle $C$. The nonroot heads on $R$ have indegree at most two, while the heads on $C$ have no indegree restriction. Then $J$ has a Hamilton path with an endpoint that omits exactly one arc of $C$ and deviates from the reference choice at an even number of heads on $R$.

We induct on the size of $J$. If the cycle arc entering $j$ is unusable, then $j$ dominates $C$: any path to another cycle vertex that avoids $j$ extends around the cycle to the tail of that arc. The dominated set is exactly $C$, since $R$ avoids $j$ and covers its complement. Apply $A$ inside the factor with the path following $C$ from $j$, and outside with $R$; then take the snake product. For a loop, retaining $R$ suffices. Now assume that every reference arc of $C$ is usable. Remove unusable arcs. If every head has indegree at most two, use Section~4; otherwise some cycle head has at least three incoming choices.

\subsection*{An extra root arc into the path}
Delete an arc $e=\rho\to b$ entering $R$ to obtain $D$. A parallel copy is handled by deletion, induction, and lifting. Otherwise, $D$ still contains $R$ and a first entry into $C$. Every avoiding witness for a cycle parent tail that used $e$ can instead follow $R$ to $b$, erasing cycles from the resulting walk. Hence all cycle choices remain usable, and $F(D)$ contains a triangle. At $b$ the reference arc is forced, so the whole flip graph of $D$ doubles. If the auxiliary part is empty, use $A$ with a path that first enters $C$ and then follows it. Its endpoint omits only one cycle arc, and one of the two starting copies gives even deviation.

Otherwise, use $A$ to obtain an auxiliary path joining at $Y^0$. We seek an endpoint $W$ of a Hamilton path of $D$ that omits exactly one cycle arc, together with simple $W$--$Y$ paths of both parities. In a nonbipartite biconnected graph, any two distinct vertices admit such paths: take disjoint paths from them to distinct vertices of an odd cycle, stop at the first entry to the cycle, and choose either direction around it. The disjoint connections follow from Menger's theorem and may have length zero.

If $F(D)$ has no cut vertex, then $C$ has at least two first-entry vertices, because a unique first entry would dominate $C$ and make its reference incoming arc unusable. Applying $A$ to a path entering and then following $C$ from each of two entries gives two different eligible endpoints. Choose one different from $Y$.

If $F(D)$ has a cut vertex, contract forced arcs and apply the two-arm description to the default tree at that cut. Only reference cycle arcs can be contracted at cycle heads, so $C$ remains a simple cycle: the last surviving arc of a contracted loop would have been unusable. If the cycle crosses the two arms, it uses two terminal suffixes and two cross-arcs. Follow one arm, cross into the start of the cycle suffix on the other arm, and follow that suffix to its end. Applying $A$ specifies an endpoint on the active side of that arm that omits exactly one cycle arc. Exchanging the arms gives an endpoint on the other side. If the cycle stays in one arm, it is a default interval $j,\ldots,k$ with back arc $k\to j$. Take a root path to $k$ avoiding $j$, truncate it at its first entry $s$ into $(j,k]$, and continue along
\[
  s,\ldots,k,j,\ldots,s-1.
\]
This path is simple and omits only the reference arc at $s$. Its prefix enters from the end of the opposite arm, possibly jumping past $k$ before returning. Apply $A$ to obtain an eligible endpoint on the active side of the cycle arm. On the other side that arm is default, so any endpoint there is eligible. Finally restore the forced arcs.

The block-cut structure of a graph possessing a Hamilton path is a chain, with bridges included as blocks: the Hamilton path crosses each cut vertex only once. The two endpoints of any Hamilton path lie in terminal blocks and are not cut vertices. We now have eligible endpoints at both ends, possibly coming from different paths. A block containing a triangle can be traversed between distinct vertices on a route from $Y$ to one of these endpoints. Choose the parity inside that block. The single-segment splice from $W$ to $Y^0$ then allows either starting copy of $W$, and changing the copy toggles the deviation at $b$.

\subsection*{No extra root arc into the path}
If the only root arc is the first arc of $R$, contract it; this contributes no deviation. Otherwise, delete an arc $d=\rho\to j$ entering $C$. If the deletion graph is nonempty, apply induction to obtain a first row $Z$, and decompose using the incoming arc at $j$ of the last row. If $Z$ does not use that arc, or already breaks $C$ at $j$, either available starting copy is adequate. A required auxiliary seam follows from $A$.

Otherwise, both endpoints use the reference arc $t\to j$. In the auxiliary graph, the path from $j$ along $C$ to $t$, then through $t\to\rho$ and all of $R$, is spanning. Specify this path using $A$. Map the endpoint back and insert the unique arc of $Z$ that enters $C$ from $R$. It does not enter $j$. The resulting seam projects to a row $X$ that agrees with $Z$ on all cycle coordinates and is default on $R$. A shortest flip path from $Z$ to $X$ is even and preserves $t\to j$, so the segment-splicing lemma applies. If the deletion graph is empty, all states are auxiliary, and the same spanning path supplies the endpoint.
\section*{6. Chain orders}
Consider the default chain $0\to1\to\cdots\to p$. Its additional arcs are root arcs and backward arcs $j\to i$ with $i<j$. A position is called active when it uses a nondefault label. An assignment is legal exactly when every selected backward arc $j\to i$ has an active position in $(i,j]$; otherwise the default arcs in that interval close a directed cycle. Conversely, in a backward trace of parents, every active position either leads directly to the root or leads to a strictly later active position, so the trace must terminate. In particular, loops cannot be used.

There is a Hamilton path starting from the all-default row with the property that, for every prefix, the rows on which that prefix is entirely default form an initial interval of the order. Construct the path from right to left. When position $i$ is introduced, first traverse the previous suffix order with $i$ default. Along that same suffix order, the permissible nondefault labels at $i$ accumulate monotonically: once $(i,j]$ contains an active position, it continues to do so. Starting at the first row where a nondefault label is available, traverse each clique of permissible labels, beginning with the label at which the preceding row ended. Reverse this added traversal and attach it to the last row of the suffix order by changing only $i$. The initial-interval property is preserved.

\subsection*{A main chain with two arms}
Attach nonempty arms $U$ and $B$ at positions $t$ and $s$, respectively, where $0\le s\le t\le p$. The only arcs from the main chain into the arms are their default attachment arcs. Inside each arm allow default and backward arcs, and allow cross-arcs only from the terminal vertex of the other arm. Arcs from an arm into the main chain may enter only positions $1,\ldots,s$. Fix the incoming labels of the arms without creating a cycle. Then either both arms are default, a state denoted $T$, or exactly one arm is active: if both were active, the last active position in each arm would take its parent at the terminal vertex of the other arm, creating a cycle. Contracting the fixed arcs inside the arms projects every arm vertex to position $s$ or $t$ and keeps the arc labels distinct.

We prove two assertions. First, a Hamilton path can start with the main chain entirely default. Second, if $t=p$, $s<p$, and the only additional root arc of the main chain is $0\to p$, then a supplied simple path from a specified arm state $Y$, through exactly the $B$-active side, to $T$, permits the arm state of the first tree to be exactly $Y$.

With the opposite arm held default, regard its cross-arcs as extra root arcs. Reverse the $U$ chain order up to $T$ and then follow the $B$ chain order, producing layers $V_1,\ldots,V_\lambda$. For $s<t$, a vertex $i$ of $U$ projects to $t$ exactly when its first $i$ arm positions are default, while a vertex $j$ of $B$ projects to $t$ exactly when the first $j$ positions of that arm contain an active position. Hence every vertex projects to $t$ in a suffix of the layers. If $s=t$ or $s=0$, the main-chain and arm choices are independent and a snake product suffices. In assertion two, use the supplied path to $T$ and then the $U$ side.

Suppose now that $0<s<t$. Split the main chain into the low part $1,\ldots,s$ and the high part $s+1,\ldots,p$. Let $K$ denote the main-chain rows when all arm tails are projected to $s$. In the high chain order, let $J$ be the set of rows having an active position in $(s,t]$; this set is a suffix. If $J$ is empty, the choices are again independent. Otherwise, let $C_*$ be the low-default row that uses the first high row in $J$. The chain order for $K$ begins with all low-default rows in the high chain order.

For an arm label $y$, let $\tau(y)$ be the first layer in which its tail projects to $t$, ignoring labels that never do so. The added rows obtained by moving this tail are exactly $W_y\times J$. Here $W_y$ consists of the nondefault low rows whose highest active position uses $y$ and whose lower positions satisfy the chain criterion after every tail later than $s$ has been replaced by $s$. Indeed, a nonmaximum active low position already has a later active low position before any tail beyond $s$ is reached; only the highest active low position requires the high part to supply an active position. The increments for distinct labels are disjoint, even when several tails move. Therefore layer $V_h$ consists of $K$ together with all increments whose threshold is at most $h$.

Traverse the common prefix before $C_*$ by alternating directions in the arm-layer path so that its last row ends in $V_1$, and then visit $C_*$ in $V_1$. In the second assertion, $J$ consists of all nondefault high rows because the highest active position must use $0\to p$. The common prefix contains only the all-default main row. Visit that row along the supplied path from $Y$ to $T$, and then move backwards along the initial $V$-portion to $V_1$.

For odd $h$, group $h$ consists of $K$ from $C_*$ onward together with all increments whose threshold is odd and at most $h$. Move exactly those tails, use the same high order, and delete the common prefix of the resulting chain order. This yields a path starting at $C_*$. For even $h$, use only increments of even threshold at most $h$. When this collection is nonempty, place their labels at the root of an auxiliary low chain and project every other nondefault tail at $0$ or past $s$ to $s$. The highest active low position must then use a selected label. A lower position may still use an original root label, because a later active low position preserves legality after the projection. The auxiliary chain order without its default row is the disjoint union of the required $W_y$. Snake through its product with $J$, so that the first row differs from $C_*$ in one low label.

Process the groups in increasing order of $h$. For every nonfinal group, traverse $V_h$ forwards and $V_{h+1}$ backwards. An odd group returns to $C_*$; the next even group starts and returns at its neighbor, so it can be followed by the next odd group at $C_*$. If the even group is empty, change layers at $C_*$. Traverse the final group forwards only, or omit it if it is empty. Layer $V_h$ is exactly the disjoint union of its own group and the preceding group, with only group $1$ present on the first layer. A layer change preserves all main-chain labels and changes one arm head. Together with the common prefix this produces the required Hamilton path.

\section*{7--8. Selecting a compatible endpoint}

Let \(\mathcal F(G)\) denote the graph of rooted spanning out-arborescences, with an edge whenever one incoming arc is replaced by another arc having the same head. Assume for contradiction that the prescribed-start theorem fails, and choose a counterexample \((G,r,P)\) minimizing \(|V(G)|+|E(G)|\). The theorem is applied only to strictly smaller rooted graphs. By the reductions for parallel arcs, unusable arcs, forced arcs, and dominator products, we may assume that \(G\) is simple, that every arc is usable, that every nonroot vertex has at least two incoming arcs, and that no nonroot vertex dominates another. Extend \(P\) at its terminal vertex until no further extension is possible. It is enough to find a first tree containing this extension, which we continue to denote by \(P\). The reductions have already removed the trivial one-state instance.

We recall the root-arc decomposition. Delete a root arc \(e=r\to v\) that does not lie on \(P\), put \(D=G-e\), and take a Hamilton path \(Q\) of \(\mathcal F(D)\) starting at a tree \(Y\) containing \(P\). Minimality guarantees such a path, since an alternative usable incoming arc of \(v\) produces a tree avoiding \(e\). Let \(q\) be the last tree of \(Q\), and let \(f=z\to v\) be its incoming arc at \(v\). The row graph \(L\) consists of the trees of \(D\) using \(f\), and its rows occur in \(k\) maximal consecutive segments of \(Q\). A row \(X\) has its original copy \(X^1\) and the copy \(X^0\) obtained by replacing \(f\) with \(e\). The remaining trees of \(G\) that use \(e\) form the auxiliary part, represented by the tree graph of the strictly smaller rerooted graph \(H\). If \(H\) has trees, its path can be attached to a row \(X^0\); moreover, the seam-path lemma allows any root-to-\(z\) path occurring in \(L\) to be prescribed in the projection \(X\). When the auxiliary part is absent, the doubled segments can be traversed without prescribing an endpoint.

We will use two consequences of the ladder splicing theorem. First, an even simple path in \(L\) from \(Y\) to \(X\), including a path of length zero, allows the splice from \(Y^1\) to \(X^0\). Second, suppose the start may be any \(Z^1\) with \(Z\) in a row set \(W\) containing \(Y\). If \(Y\) has a neighbor in \(W\) and the splice to \(X^0\) nevertheless fails, then its unique neighbor in \(W\) is \(X\). For \(k\ge2\), \(X\) separates \(Y\) from \(q\) in \(L\), and \(q\notin W\). We also use the separate failure consequence that, for \(k\ge2\), failure with the fixed start \(Y^1\) yields some cut vertex separating \(Y\) from \(q\), even when \(Y\) has no allowed neighbor. These statements concern only the existence of a local splice; they say nothing about the cost of finding one.

\paragraph{The prescribed path is not spanning.}
Take any \(e\) as above. The first copy is constrained only when \(P\) uses \(f\) to enter \(v\); otherwise the free-start splice preserves \(P\). Suppose we are in this constrained case and that the auxiliary part is nonempty. Put
\[
 W=\{Z\in V(L):P\subseteq Z\}.
\]
A deepest vertex of \(Y\) outside \(P\) is a leaf. It has an alternative incoming arc, which can be inserted at that leaf without altering any arc of \(P\). Hence \(Y\) has a neighbor in \(W\).

Assume that no choice of seam and permitted start succeeds. Then the unique \(W\)-neighbor of \(Y\) must be the projection \(X\) of every available seam. By the seam-path lemma, every root-to-\(z\) path occurring in \(L\) is the root-to-\(z\) path of this same \(X\). In particular, the prefix of \(P\) ending at \(v\) is fixed throughout \(L\). Every incoming arc of a vertex \(h\) lying after \(v\) on \(P\), or lying outside \(P\), remains usable in the graph defining \(L\). To see this, take a root-to-tail witness avoiding \(h\). If it visits \(v\), replace the part up to \(v\) by the prefix of \(P\) through \(f\), and erase any resulting repetitions. This produces an \(h\)-avoiding witness in the restricted graph. If the witness does not visit \(v\), no replacement is needed.

Let \(m\) be the last vertex of \(P\). Suppose first that \(P\) has a changing head in \(L\), so \(m\) lies strictly after \(v\). For \(k\ge2\), the failure consequence says that \(X\) separates \(Y\) and \(q\); for \(k=1\), the one-segment cut-vertex consequence gives a cut vertex \(X\) with \(Y\) and the other endpoint on opposite sides. The boundary-row case would allow the splice from \(X^1\). Since \(X\in W\), the heads on \(P\) are comparable in \(X\). By the two-arm cut-vertex lemma, all changing heads on \(P\) lie on one side of \(X\). The other side consists entirely of rows in \(W\). We may suppose that \(Y\) lies on this other side. For \(k\ge2\), this follows because \(q\notin W\); for \(k=1\), reverse \(Q\) if necessary, so that its opposite endpoint lies in \(W\), and apply the same splicing consequence again. The row graph and the seams are unchanged by this reversal. If the reversed path also fails, its first row has a neighbor in \(W\) by the leaf argument, and the same seam projection must be its unique \(W\)-neighbor.

The side consisting entirely of rows in \(W\) contains only \(Y\): any other vertex in that connected component would give a first edge of a path from \(Y\) avoiding \(X\), and hence a second \(W\)-neighbor. Let \(t\to y\) be the incoming arc changed in passing from \(X\) to \(Y\). The cut-vertex lemma implies that every head changing on the opposite side is an ancestor of \(t\) in \(X\). Indeed, the proof of that lemma finds, below any such head, a legal one-step change on its side of \(X\); the mutual-subtree obstruction between this change and \(t\to y\) places \(t\) below the head. The opposite side contains \(m\) and every vertex outside \(P\) other than \(y\), because those vertices have alternative usable incoming arcs in \(L\), whereas the singleton side changes only \(y\). Consequently the root-to-\(t\) path in \(X\) contains all of \(P\). It avoids \(y\), since \(t\to y\) is a legal change at \(X\). Appending \(t\to y\) gives a simple extension of \(P\), a contradiction.

It remains that \(P\) is fixed throughout \(L\). Now \(m=v\), by usability of the alternative arcs into later heads, and \(W=V(L)\). The case \(k\ge2\) is impossible because \(q\notin W\). For \(k=1\), consider the two orientations of \(Q\). Each endpoint has the same unique neighbor \(X\), because every available seam has that projection. Therefore \(L\) is a three-vertex path: its two endpoints must be the predecessor and the successor of \(X\) in \(Q\). Its two edges change distinct heads, since two changes at the same head would form a triangle. These are precisely the two vertices \(a,b\) outside \(P\), since every such head can change. By the two-arm cut-vertex lemma they are leaves of \(X\) with mutually pointing alternatives. Number the vertices of \(P\) from \(0=r\) to \(v\); their default attachments occur at positions \(s\le t<v\), where the last inequality follows from maximality of \(P\). Apart from \(e\), every nondefault arc within \(P\) goes backward; otherwise its head, other than \(v\), could change in \(L\). No alternative arc enters \(v\) except \(e\), because \(Q\) consists entirely of \(f\)-rows. Finally, an arc from either external vertex to a head on \(P\) can enter only at a position at most \(s\): otherwise its tail could be reached via the attachment at \(s\) and, if needed, the mutual arc, while avoiding its head. The graph is therefore the main-chain construction with two singleton arms, and the first variant of the two-arm chain lemma supplies a first tree containing \(P\), a contradiction.

\paragraph{The prescribed path is spanning.}
Write \(P=0\to1\to\cdots\to n\) with \(r=0\). Choose \(e=0\to v\) not on \(P\), so \(v\ge2\), and take \(Q\) in \(D\) starting at \(Y=P\). If its last tree uses an arc different from \(f=(v-1)\to v\), use that last incoming arc for the decomposition. The first tree then has only its original copy, so the free-start splice suffices. Assume instead that the last tree \(q\) uses \(f\) and that the \(f\)-auxiliary part is nonempty.

If \(q\) can change its incoming arc at \(v\) to a third arc \(g\notin\{e,f\}\), a free-start splice is still possible. Let \(Z=q-f+g\). If \(Z\) is not the penultimate tree of \(Q\), retain the prefix through \(Z\), use the edge \(Zq\), and reverse the remainder of the old suffix. The new last tree is the old successor of \(Z\); it cannot use \(f\), because the only \(f\)-tree adjacent to \(Z\) by a change at \(v\) is \(q\). If \(Z\) is penultimate, use \(g\) for the decomposition of the shortened path ending at \(Z\). Its omitted final tree \(q\) is a single-copy tree under this decomposition, and the free-start splice still covers the remaining rows and single-copy states. Insert \(q\) into the rung \(Z^1Z^0\), which the free-start construction traverses at the terminal row \(Z\). Both new transitions change only the incoming arc at \(v\). We may therefore assume that no such third arc can be inserted at \(q\).

If every head strictly after \(v\) has at most two incoming arcs in \(G\), apply the single-cycle parity lemma in \(H\). Its reference root path is \(v,\ldots,n\), and its reference cycle is \(0,\ldots,v-1,0\). The arc \((v-1)\to0\) is forced in \(H\), so the unique missing cycle arc has head different from \(0\). Map the endpoint back to \(G\), restore the missing cycle arc, and then replace \(e\) by \(f\) to obtain a seam row \(X\). Restoring the arc reconnects \(v-1\) outside the \(v\)-subtree: the cycle prefix up to the tail of the missing arc is already attached to \(0\). Thus the seam is legal. The heads at which \(X\) differs from \(P\) are exactly the even set of nonreference heads on the reference root path, excluding the root \(v\). The parent-before-child path has this even length and preserves \(f\). Hence the even-path splice works.

Now suppose that some head \(h>v\) has at least three incoming arcs. As in the nonspanning case, every permissible incoming arc at a head after \(v\) remains usable in the restriction defining \(L\). The row graph has a triangle at \(h\). It also has a Hamilton path starting at \(Y\), by minimality applied to the graph with all other incoming arcs at \(v\) removed. Its block-cut tree is therefore a path with \(Y\) in an end block. In a two-connected nonbipartite block, any two distinct vertices can be joined by simple paths of both parities, by joining them disjointly to an odd cycle and choosing one of the two arcs of that cycle. Thus, if the first block is nonbipartite, every seam works. Otherwise, let \(T\) be the entry cut vertex of the first nonbipartite block as seen from \(Y\). Any seam projecting strictly beyond \(T\) can use that block to obtain even parity. If no seam works, every seam projection lies at \(T\) or on its \(Y\)-side.

In the restricted graph defining \(L\), remove unusable arcs and contract forced arcs. The forced arcs belong to \(P\), so each contracted vertex represents a contiguous interval of \(P\). Applying the two-arm cut-vertex lemma to \(T\), the resulting tree of \(T\) has two arms \(U\) and \(B\), in the order in which the projected path \(P\) traverses them. The path follows all of \(U\) before crossing from its end into \(B\), so \(Y\) lies on the \(B\)-active side. That side together with \(T\) is bipartite. If the block containing \(v\) lies on \(U\), the root-to-\(z\) path that first follows \(B\) to its end and then follows nondefault arcs into \(U\) to the contracted block of \(z,v\) can be made the seam's projected root-to-\(z\) path. To reach \(z\), expand the path only to \(z\) inside the final forced block. This puts the seam strictly on the \(U\)-side, which works. If the block of \(v\) lies on \(B\), then \(h>v\) also lies on \(B\) and is not contracted. Its three usable choices produce a triangle within the \(B\)-side together with \(T\), contradicting bipartiteness.

It remains that \(v\) belongs to the root block. This block is exactly \(0,\ldots,v\), because the arcs at every later head are still usable and there are at least two of them. For \(k\ge2\), replace \(T\) by a cut vertex separating \(Y\) from \(q\), supplied by the fixed-start splicing failure. For \(k=1\), the original \(T\) already separates the two endpoints of the Hamilton path \(Q\). Name its two arms as before; \(Y\) lies on the \(B\)-active side and \(q\) on the \(U\)-active side. Their default attachments in the original graph are \(v\) for \(U\) and some \(s\le v\) for \(B\). In fact \(s<v\): otherwise a path avoiding \(v\) could exit neither arm through the only two outgoing arcs of the root block in the restricted graph, so \(v\) would dominate the arm vertices in \(G\) as well. This last implication uses that every original arc into a head after \(v\) is retained and that any path avoiding \(v\) already avoids the deleted incoming arcs at \(v\).

For \(s<i<v\), the tail of any nondefault arc entering \(i\) lies in \(i+1,\ldots,v\). A tail before \(i\) would permit an immediate change. A tail in \(B\) can be reached while avoiding \(i\) via its attachment at \(s\), and a tail in \(U\) can be reached by continuing to the end of \(B\) and then taking nondefault arcs into \(U\). Either alternative would contradict that the incoming arc at \(i\) is forced in \(L\).

If \(v\) has only \(e\) and \(f\), the graph is the second main-chain construction, with main chain \(0,\ldots,v\) and nonempty arms at \(s<v\) and \(v\). In this case \(k=1\). The prefix of \(Q\) ending at \(T\) traverses the \(B\)-active side and then the default state, giving exactly the prescribed arm sequence required by the second variant of the two-arm chain lemma. That construction starts at \(P\).

Otherwise every third incoming arc of \(v\) has its tail in \(U\). Indeed, all vertices outside \(U\) lie outside the \(v\)-subtree of \(q\), because \(q\) is \(U\)-active and \(B\) is default; such an arc could be inserted at \(q\). After removing \(e\), the prefix \(0,\ldots,s\) is forced. To see this, for \(1\le i\le s\) the only outgoing arc of \(\{0,\ldots,i-1\}\) is \(i-1\to i\): any other forward arc into a forced prefix head would make that head changeable, the other incoming arcs at \(v\) originate in \(U\), and the two default attachments are the only exits from the root block. The remaining graph has two arms, namely \(B\) and the extended arm \(s+1,\ldots,v,U\). The \(B\)-active side and the default state agree with those of \(L\). The prefix ending at \(T\) of a Hamilton path of \(L\) starting at \(P\) therefore supplies their order. Keep \(B\) default and append the extended arm's chain order after its default state, using arcs from the end of \(B\) as extra root arcs for that order. This gives a new Hamilton path of \(\mathcal F(D)\) starting at \(P\).

The new path ends at a tree not using \(f\). In fact the extended arm admits a state with \(s+1\) nondefault. First activate \(v\) using a third incoming arc from \(U\); its tail is reachable from the end of \(B\) by nondefault arcs in \(U\). Then activate \(v-1,\ldots,s+1\) in descending order, using for each head its alternative from the interval after it and at most \(v\). The chain order places all trees default at \(s+1\) in an initial segment, so its last tree is nondefault at \(s+1\). If the largest nondefault position in \(s+1,\ldots,v\) were less than \(v\), its chosen tail and all intervening heads would lie in a default interval before or at \(v\), creating a cycle. Hence \(v\) is nondefault in that last tree. Using its actual incoming arc for the decomposition restores the free-start case. This final contradiction proves the prescribed-start theorem.

\paragraph{Two structural observations.}
Deleting the root and taking strongly connected components gives a product decomposition of the flip graph. For each component add an artificial root and redirect to it the tails of arcs entering the component, retaining the original labels. A parent trace that leaves a component cannot return. Thus local acyclicity in every component is necessary and sufficient for a global arborescence. A prescribed path visits each component in one contiguous interval, imposing one artificial-root-starting path there. Snake order in the product preserves the required start.

After removing unusable arcs and contracting forced arcs, a degree-one state must be a chain $0,\ldots,n$. Each leaf of the tree has another usable incoming arc that can be flipped in directly. The unique admissible flip enters the terminal vertex and is $0\to n$: otherwise vertex $1$ would have no alternative incoming arc. For $n=1$ this is the two-parallel-arc case. For $n\ge2$, suppose a second degree-one chain exists. It starts with $0\to n$, since otherwise it follows the first chain throughout, and it ends at $1$, since $0\to1$ is its unique flip. If the chains share an arc, choose the shared arc $i-1\to i$ with largest head $i$. For $i\le j<n$, the arc $j\to j+1$ is unused and cannot be flipped into the second chain, so $j+1$ precedes $j$ there. Hence all vertices larger than $i$ precede $i$; the other incoming arc of $i$, which is backward in the first chain, becomes a flip in the second, a contradiction. The chains therefore have no common arc. The same reverse-order relations make the second chain the reversal of the first. An extra arc would yield another legal flip in one of the two chains. Thus the graph consists of both root-end arcs and the adjacent bidirectional chain. Each arborescence corresponds to a split position, taking forward-chain parents before the split and reverse-chain parents after it; any other assignment creates a two-cycle. The flip graph is the $(n+1)$-vertex path.
\clearpage
\part*{II. An output-sensitive construction}

\noindent\textbf{Statement under review.}
Let \(n\) and \(m\) denote the vertex and arc counts, and let \(T\) be the number of rooted spanning out-arborescences. The construction below proposes deterministic \(O(n+m+T)\) total time and \(O(n+m+T)\) words of \(\Theta(\log(2+n+m+T))\) bits for the same prescribed start and single-parent transitions as in Part~I. It outputs the first complete tree and then \(T-1\) change records; it is allowed to construct the entire event path before producing the first output. No input-linear working-space guarantee, no bound on initial delay, and no constant-delay or contest-performance claim is asserted. Here ``under review'' records editorial signoff rather than a formal verification status. No mathematical counterexample is known at the audited chain-lifting, cut/bridge-recognition, and sparse splicing/endpoint-scheduling interfaces, but this is not a second blanket independent proof audit, and none of Part~II is Lean-verified.

\paragraph{What is separate from Part I.}
The Lean development covers the existence theorem only. The bounds below are argued on paper; they require chain-compression lifting, sparse splice construction, and recursive scheduling to implement precisely the local operations paid for in the final ledger. The prototype is not an implementation of these interfaces and is not used as evidence for the stated bound. This author-review version retains the full proposed proof rather than treating those interfaces as black boxes.

\section*{1. The split and its cost}

Use $A$, $B$, and $C$ for the three recursive specifications arising in the endpoint construction of Part~I. In $A$, the first tree must contain a prescribed root-starting path $P$. In $B$, every head has indegree at most two, and the reference arcs consist of a root-starting path $R$ together with vertex-disjoint directed cycles covering all vertices. The first tree must contain $R$, omit exactly one reference arc on each cycle, and satisfy the suffix requirement of Section~4 of the endpoint construction: if $S$ is the marked suffix of $R$, delete the vertices of $R$ preceding $S$; every cycle vertex reachable from $S$ in the remaining graph must lie in the subtree rooted at the first vertex of $S$ in the first tree. In $C$, the reference consists of $R$ and one cycle; every head on $R$ has indegree at most two, and the first tree must omit exactly one cycle arc and differ from the reference at an even number of heads on $R$. Whenever a returned path has no prescribed orientation, reverse it so that the qualifying endpoint comes first.

Write $t=t(G)$, and let $d_i$ be the number of admissible incoming arcs at the nonroot head $i$. Set $\rho=\sum_i(d_i-1)$. An arc is admissible if it belongs to at least one rooted spanning tree; parallel arcs are distinguished by their labels. The parent-before-child replacement argument of Section~1 of the endpoint construction makes the flip graph connected. In any spanning tree of that graph, the projection onto head $i$ must change at least $d_i-1$ times. Since a flip changes only one head,
\[
  1+\rho \le t \le \prod_i d_i \le 2^\rho .
\]
If a rooted partial arborescence is fixed, every admissible arc at a head outside it is still realizable: begin with a tree containing that arc and then install the arcs of the partial arborescence in parent-before-child order. The same lower bound therefore applies to the remaining choices.

Choose a deletable root arc $e=r\to v$, put $D=G-e$, and choose an arc $f=z\to v$ of $D$. Let $L$ be the set of trees of $D$ containing $f$, and write $\ell=|L|$. Every row of $L$ has its original tree and a copy obtained by replacing $f$ with $e$. In every remaining tree using $e$, vertex $z$ lies below $v$. Replacing $e$ by $z\to r$ then produces exactly a tree of $H$, the rerooted graph with root $v$ obtained by deleting all incoming arcs of $v$ and adding $z\to r$. If $z=r$, or if $v$ cannot reach all vertices in $H$, we declare $H$ empty. Thus, with $d=t(D)$ and $h=t(H)$,
\[
  t=d+\ell+h .
\]
In the usual split, $f$ is the incoming arc at $v$ in the last tree of the path for $D$. If that last tree admits a flip to a third parent arc at $v$, the split may instead use the third arc even though the last tree itself does not use it; see Section~7. Sections~2 and~3 of the endpoint construction treat the case in which $L$ appears in several runs along the path for $D$.

\paragraph{The cost of copying at every level.}
Take nonroot vertices $1,\ldots,a$, both directions between consecutive vertices, and the two root arcs $r\to1$ and $r\to a$. Prescribe the spanning path $r\to1\to\cdots\to a$. Each tree is determined by its cut position, so $T=a+1$. Deleting $e=r\to a$ gives $d=\ell=1$. In $H$, the arcs $a\to a-1$ and $a-1\to r$ are forced. Contracting them leaves $1,\ldots,a-2$ together with a new root, giving a smaller graph of the same form whose new reference path is the increasing chain. Copying and trimming the entire graph at every level costs $\Theta(a^2)$ time, and copying the whole long child path at every level does as well. These are costs of those implementations, not a lower bound for the problem. A separate cost arises when an endpoint subproblem is solved twice; the next family propagates that cost through the recursion.

Let $G_0$ have the arcs $0\to1\to2$, $0\to2$, and $2\to1$. To obtain $G_j$ from $G_{j-1}$ with last vertex $N$, append vertices $z,v,w$, redirect every outgoing arc of the old root except $0\to1$ so that its tail is $z$, and add
\[
  N\to z\to v\to w,\qquad 0\to v,\qquad 0\to w,\qquad v\to z .
\]
Prescribe the increasing spanning path. Keep the relative order of the old arc labels, placing both $0\to v$ and $v\to w$ before $0\to w$. When the original construction chooses $e=0\to v$, vertex $w$ is the only head with a free choice in $D$, and $d=\ell=2$. In $H$, the path $v\to z\to0$ is forced; after contraction, the graph is the old graph with $w$ attached by two parallel root arcs. Hence $T_j=2T_{j-1}+4=7\cdot 2^j-4$.

If the original procedure first attempts the ordinary splice, computing $H$ deletes the earlier arc $v\to w$, recurses on the old graph, and starts with the copy using $0\to w$. The splice projection differs from the prescribed path only at $w$. The two-row ladder would have to connect opposite vertices of a four-cycle by a Hamilton path, which is impossible. The parity procedure then finds that $N\to z$ is inadmissible in $H$, that $z\to0$ is forced in the cycle factor, and computes the same old graph with the same prescribed path once more. The two recursive calls and the explicit materialization of the rows of $H$ alone imply $W_j\ge 2W_{j-1}+\Omega(T_j)$, and hence $W_j=\Omega(T_j\log T_j)$. This is why the endpoints must be chosen before the recursive calls are made.

We perform linear preprocessing on entry, compressing parallel choices and the bidirected chains that can later be restored. At a split we build only a constant number of subgraphs of the compressed graph, determine the endpoints first, and solve each child path only once. On return we alter only the rows involved in the splice; when undoing a compression, we alter only the runs at which the tree count increases. We first explain how a tree is identified in this representation.

\section*{2. One-time construction of collision-free tree keys}

We use the term \emph{trimming} for the following operation: remove arcs entering the root, self-loops, and inadmissible arcs, and contract all forced arcs. Admissibility is determined by whether the head dominates the tail. A head with only one admissible incoming arc forces that choice. Finding the dominator tree and performing the trimming both take linear time; see Lemmas~1--3 of Gawrychowski and Knapik~\cite{gawrychowski-knapik}. Contract the forced forest in one operation; admissible labels remain admissible in the contracted graph. Trimming preserves both $t$ and $\rho$. The trimmed graph has at most $t$ vertices and at most $2\rho$ arcs, since every remaining nonroot head has at least two incoming arcs.

\paragraph{Counting bidirected chains.}
Call a vertex \emph{ordinary} if it has exactly two incoming arcs, their tails are distinct, and both reverse arcs are present. All remaining vertices, including the root, are \emph{exceptional}. The bidirected adjacencies among ordinary vertices form disjoint paths, including isolated vertices: a cycle consisting entirely of ordinary vertices would admit no entry from the root. The number of exceptional vertices plus the number of ordinary paths is $O(\log^2(2t))$. The argument below allows arbitrary arc multiplicities.

The claim is immediate if only the root remains. Otherwise, Lemma~6 of Gawrychowski and Knapik~\cite{gawrychowski-knapik} yields arc-disjoint trees $A_0$ and $B_0$ such that every arc is not a back arc (from a descendant to an ancestor) in at least one of the two trees. For either tree, take two depth-first preorders using opposite orders of the children. Every nontree arc that is not a back arc has its tail before its head in at least one of these preorders. For a fixed preorder, choose one such arc at each head where possible. Any subset of these arcs can simultaneously replace the corresponding parent arcs, because all parents still precede their heads. Thus each preorder accounts for at most $\log_2 t$ heads. A head of indegree at least three has an arc outside both trees, so there are at most $4\log_2 t$ such heads. The number of leaves of $A_0$ is also at most $\log_2 t$: any subset of the leaves can take their $B_0$ parents instead, since any resulting cycle would have to lie entirely among the changed leaves, whose incoming arcs then all belong to $B_0$.

Cut $A_0$ at the root, at branch vertices, at heads of indegree at least three, and at arcs of $A_0$ that are not back arcs in $B_0$. This produces $O(\log(2t))$ segments; the total outdegree of the branch vertices is at most twice the number of leaves. Within a segment, the vertices appear in reverse ancestor order in $B_0$. If a step has no direct reverse arc, the corresponding $B_0$ path has at least two edges. Some edge of this path is not a back arc in $A_0$, because moving upwards through at least two strict ancestor steps in $A_0$ cannot end at the immediate parent. These $B_0$ paths are edge-disjoint inside a segment. Each segment therefore requires only $O(\log(2t))$ further cuts. The interior vertices of the resulting segments are ordinary, and the bidirected edges inside a segment join them. This proves the bound. Algorithmically, find the ordinary vertices by radix-sorting ordered endpoint pairs and checking for the reverse arcs.

\paragraph{The group and the weights.}
Build the following finite abelian group $\Gamma$ once, for the trimmed original input only. Set $e_r=0$, introduce a generator $e_i$ for each nonroot vertex, and impose the relations
\[
  d_i e_i=\sum_{p\to i} e_p ,
\]
where the sum ranges over all incoming arcs of $i$, with multiplicities. The determinant of the relation matrix is $T$. Indeed, expanding multilinearly in the rows chooses one incoming arc at every head. A selection containing a cycle gives dependent rows, while a tree gives a unit triangular matrix in ancestor order. Thus $|\Gamma|=T$. Choose an arbitrary cyclic order $p_1,\ldots,p_{d_i}$ of the labelled parents at each head $i$, and assign to the $j$th arc the weight $\sum_{a=1}^j(e_i-e_{p_a})$. The key of a tree is the sum of the weights of its chosen arcs.

The tree keys exhaust $\Gamma$. To see this, run rotor routing~\cite{rotor} starting from vertex $i$: at each nonroot vertex, advance the parent arc to the next arc in its cyclic order and follow the new parent. The walk reaches the root; otherwise a vertex visited infinitely often would force every possible parent to be visited infinitely often, and following the original tree toward the root gives a contradiction. The final parent choices contain no cycle. If a hypothetical cycle contains no changed vertex, it was already present initially. If it contains a changed vertex, following its final outgoing rotor step around the cycle forces strictly increasing last-departure times. Each advance changes the key by the generator of the current vertex minus the generator of the next vertex, including when the rotor wraps around. The total change is $e_i$. Thus a nonempty set of tree keys is closed under adding all generators. Finiteness implies that this set is all of $\Gamma$; since there are $T$ trees and $T$ group elements, the keys are bijective. The algorithm never runs the rotor walk and uses keys only for trees already known to be valid.

\paragraph{Computing and representing the keys.}
Retain the first two generators of every ordinary chain, or all generators if the chain is shorter. The interior relations $2e_i=e_{i-1}+e_{i+1}$ give
\[
  e_i=(2-i)e_1+(i-1)e_2 .
\]
This is integral elimination: remove the interior relations used to express the next generator, but keep the two endpoint relations. The remaining dimension is $O(\log^2(2T))$. Each arc contributes at most two coefficients after substitution, and every coefficient has absolute value $O(T^2)$. The Smith normal form algorithm with transformations of Kannan and Bachem~\cite{kannan-bachem} yields the cyclic factors and the coordinates of the retained generators. Its polynomial bit complexity is $\operatorname{polylog}(2T)=O(T)$ here, and multiword integers suffice. The normal form also determines $T$.

At most one factor has order greater than $\sqrt T$; use modular addition for that factor. Discard the order-one factors and greedily group the remaining factors in order, allowing a group product of at most $\sqrt T$. Products of adjacent groups multiply to more than $\sqrt T$, so there are at most three groups. For a group of order $b$, store the sum of every pair of elements, indexed by mixed-radix encodings. Recursively enumerate pairs of input digits while accumulating the output index. Every internal node branches at least twice, so the enumeration takes $O(b^2)$ time; inverses can be recorded simultaneously. Group addition, subtraction, and direct-address encoding now take constant time. Recover the remaining generators along each chain by the arithmetic-progression recurrence, and then form arc weights by cumulative addition at each head. The total cost is $O(n+m+T)$.

\section*{3. Preprocessing and endpoint constraints}

For $A$, begin with trimming. If some nonroot vertex dominates another vertex, split the graph simultaneously along the dominator tree into factors. Each vertex $u$ with children defines a factor whose root is $u$ and whose nonroot vertices are the immediate children of $u$. For any admissible arc $x\to y$ entering a child $y$, the tail $x$ lies in the dominator set of $u$ but not in that of $y$. Project $x$ either to $u$ itself or to the first child on the dominator-tree path from $u$ to $x$. Repeated application of the dominator product from Section~1 of the endpoint construction gives a bijection, preserving heads and arc labels. To compute all projections, traverse the dominator tree depth-first, recording on the stack the current child of each ancestor, and project each arc while scanning its tail. The path $P$ induces a root-starting path in each factor: once $P$ leaves a dominator set that it entered through its dominator, it cannot reenter that set. Inside a factor no nonroot vertex dominates another, since otherwise those vertices would not be siblings in the original dominator tree.

Group parallel arcs by ordered endpoint pair. In $A$, if a head has at least two distinct tails, retain one arc per group, preferring an arc used by $P$. If a head has only one tail but several parallel copies, the choice of label is an independent complete-graph factor. Prefer the label prescribed by $P$, if any; initially keep only two labels, then fix the required one, solve the remaining graph once, and traverse the resulting path forwards and backwards to restore the second label. Fixing one label halves the current number of trees, allowing another trimming pass. In $C$, retain at most two arcs per parallel group, preferring a reference arc. The case $B$ already satisfies this bound. General parallel restoration proceeds one group at a time: replace each row of a maximal run using the representative label by a clique of label choices, taking the last label of one row as the first label of the next. Outside the run, the incident boundary edges change only that head, so the first tree can retain the original label. Only rows using the representative need to be scanned, and every scanned row adds a new tree whenever at least one copy is restored.

\paragraph{Inadmissible reference arcs in $B$.}
Let $s$ be the first vertex of $S$, and let $R^-$ be the part of $R$ strictly before $S$. A simple path starting at $s$ in the graph with $R^-$ deleted remains simple when preceded by the prefix of $R$ ending at $s$. Hence deleting inadmissible arcs preserves the reachability used in the suffix requirement. If the reference arc entering $j$ on a cycle is inadmissible, then $j$ dominates the whole cycle. The set $D(j)$ of vertices dominated by $j$ is a union of complete reference cycles and is disjoint from $R$: if a vertex of another cycle is reachable without visiting $j$, then that entire other cycle is reachable without visiting $j$. The reference arc at $j$ is the unique inadmissible reference arc on its cycle, and the other incoming arc $x_j\to j$ is forced. Its tail $x_j$ is the immediate dominator of $j$.

Mark all such vertices $j$ and the root as cut vertices of the dominator tree. Assign each vertex to the piece of its nearest marked ancestor, possibly the vertex itself. Root each piece at its marked vertex. For a piece rooted at $j$, replace $R$ by the path around the cycle from $j$ to its predecessor, and keep the remaining cycles as reference cycles. The arc $x_j\to j$ is fixed between pieces, and the parent piece contracts $D(j)$ to $x_j$. Every remaining arc $u\to w$ has its head in the piece of its tail or in an ancestor of that piece. For an arc crossing pieces, project its tail to $x_j$, where $j$ is the first child piece below the piece containing the head on the way to the tail. The same stack algorithm computes all projections in linear time. These pieces again form an exact product. Keep $S$ in the top piece; the other pieces carry no additional marking constraint. If a marking witness enters a removed child piece of the top piece, it first reaches $x_j$. This vertex lies in $S$ or on a marked cycle of the top piece, so the restored piece lies below $s$. For a witness whose endpoint remains in the top piece, project every portion entering a child piece through the corresponding $x_j$.

Inside a piece, all remaining forced arcs belong to the reference. Contract them simultaneously, except that when $s\ne r$ preserve the arc entering $s$ so that $R^-$ is not merged with $S$. This arc is safe to contract if it is the only outgoing arc of the root, because every other vertex then lies below $s$. Protection is necessary in general: take $R=r\to s$, the reference cycle $a\leftrightarrow b$, and the extra arcs $r\to a$ and $s\to b$. After contracting $r\to s$, the first tree could use $r\to a\to b$; expanding it would violate the requirement for $S=\{s\}$. A cycle whose reference arcs are all admissible cannot contract to a self-loop, since its last surviving arc would have been inadmissible originally. For the chain-count analysis in $B$, temporarily duplicate the only protected forced arc and mark its head as a breakpoint; duplication only doubles the tree count.

\paragraph{Preprocessing $C$.}
If the reference arc entering $j$ on the cycle is inadmissible, then $D(j)$ is exactly that cycle. Use $A$ in the inner factor with the path from $j$ to its predecessor around the cycle, and in the outer factor with $R$. Retain every admissible external arc entering $j$; such an arc need not be forced. If all reference arcs are admissible, then all forced arcs are reference arcs, and contraction changes neither the number of deviations on $R$ nor the number of missing cycle arcs. After contraction and reduction to at most two labels per parallel group, check the indegrees again. If every head has indegree at most two, use $B$ with the whole of $R$ marked.

In every product, fix all one-state factors first. If exactly one nontrivial factor remains, reuse its entire event sequence and fill in the fixed coordinates. If at least two nontrivial factors remain, form their product by alternating forward and reverse traversals, starting at the combination of their qualifying endpoints. Rebuild the events explicitly in $O(t)$ time plus the total graph size: each multiplication by a nontrivial factor multiplies the number of rows by at least two. The total number of vertices and arcs across all pieces is linear in the size of the graph on entry.
\section*{4. Bidirected chains with a single exit target}

In addition to the arcs along a chain, an ordinary vertex may have arcs entering exceptional heads; call such arcs \emph{exits}. In $A$, mark the last vertex of $P$ and the tail of every exit used by $P$ as breakpoints. In $B$ and $C$, mark the last vertex of $R$, the first marked vertex, and the tails of exits used by the reference. Protect the reference cycle in $C$ when it has length two. In $B$, protect every exit tail, since each exceptional head has indegree at most two. Also protect both ends of every ordinary chain. Each head contributes at most one arc to a prescribed path or reference, so the total number of breakpoints is $O(\log^2(2t))$. Between breakpoints, retain a constant number of vertices at either end as a buffer. This guarantees that every deletion and its two anchors lie in one segment and have nearby vertices of that segment outside them.

In every unbroken segment of a $B$ or $C$ instance, each interior vertex has one incoming and one outgoing reference arc, both along the chain. The difference between the numbers of rightward and leftward reference arcs crossing a cut is constant along the segment. If this difference is $\pm1$, all reference arcs run in the same direction and belong to $R$ or to one and the same cycle. If the difference is zero, the reference consists of consecutive adjacent two-cycles; only $B$ needs to handle this case. Retain a complete two-cycle at each end, delete whole pairs from the middle, and make both virtual arcs at the join nonreference. Keep a further constant number of vertices if necessary to preserve the buffers.

\paragraph{Choosing a deletion interval.}
If an entire segment has no exit, retain a constant number of vertices and delete an even number. Otherwise, first shorten every maximal exit-free gap to at most three vertices. A gap of length at least two retains two or three vertices, using its first and last vertices as the inner attachment points. Scan the resulting chain from left to right. Suppose seven consecutive exit positions $i_1<\cdots<i_7$ all have exits to the same head $h$, with exit-free positions allowed between them. Set $p=i_1$ and choose $q$ from $i_5+1,i_5+2$ so that $q-p$ is odd. Let $b$ be the first exit position at or beyond $q$. Then $b\le i_7$ and $b-q\le3$. Delete $x(p+1),\ldots,x(q-1)$ and retain one copy of each anchor
\[
  L_0=x(p)\to h,\qquad R_0=x(b)\to h .
\]
Thus we delete an even number $u=q-p-1$ of vertices and $k\ge4$ exits, with at most two exits at any position.

For each deletion, connect the two attachment vertices $x(p)$ and $x(q)$ in both directions. Each virtual arc keeps the label of the former inward-facing incoming arc at its head. Use a doubly linked list to process successive seven-position windows. The deletion never removes an entire run with the same target and never creates a new long gap. Each step inspects only a constant number of positions. At termination every consecutive interval whose exits all go to one head has absolutely bounded length. The scan may stop when the target changes or when a position has more than one target, since all gaps at the ends of those runs have already been shortened. The whole procedure is linear.

\paragraph{Assigning states to rows.}
Read the chain from left to right. Every tree first chooses parents to the left and then parents to the right; a right choice followed by a left choice would create a two-cycle. Call a row of the compressed graph a \emph{middle row}, or $M$ row, if $x(p)$ chooses a parent to its left and $x(q)$ chooses a parent to its right. In the original graph such a row has layers indexed by $j=0,\ldots,u$: the first $j$ deleted vertices choose parents to the left and the remaining ones choose parents to the right. In a non-$M$ row all deleted vertices have the unique direction of $x(p)$. At each layer an $M$ row keeps its old label at $h$. If it uses $L_0$, the layer also receives the deleted exit labels of offsets $i\le j$; if it uses $R_0$, the layer receives those of offsets $i>j$. Other $M$ rows have only one label per layer. Among non-$M$ rows, expand only a row using $L_0$, into the clique consisting of $L_0$ and all $k$ deleted exits. For an exit-free segment set $k=0$.

This gives an exact partition. The parent arcs from the deleted vertices to their assigned anchor tail form a continuous portion of the chain avoiding $h$. Replacing an anchor by any exit on its side therefore preserves validity. The same holds along the path between the deleted vertices and $x(p)$ in a non-$M$ row when all deleted vertices choose parents to the right. If the right anchor lies beyond $q$, no exits intervene and the intervening vertices choose parents from the right. Conversely, removing the deleted vertices from an original tree and replacing the parent at $h$ by the assigned anchor when necessary produces a unique compressed row. Every retained label still has a witness. Head $h$ keeps at least two anchors, and all other retained heads keep their indegrees. Head $h$ cannot become ordinary, because it has no reverse arcs to the anchor tails. Thus the original ordinary chains only become shorter. The absence of nonroot domination is also preserved: a root path avoiding a retained vertex can leave the deleted segment earlier through its entry-side anchor, or cross it through the virtual arc.

\paragraph{Traversing a run of middle rows.}
Each single row admits a traversal from its old label at $j=0$ to its old label at $j=u$. For an $L_0$ row the layers are nested cliques of nondecreasing size; traverse them in increasing order, taking the last label of each clique as the first label of the next. The penultimate clique has at least $1+k-2\ge3$ choices, so its last label can avoid both its entering label and $L_0$, allowing the last clique to end at $L_0$. Handle an $R_0$ row by reversal. In the other rows, simply traverse the layers in order. Crossing a layer boundary changes the parent of only one chain vertex. At either end of a maximal $M$ run, if the neighboring row is not an $M$ row, the original boundary edge changes $x(p)$ or $x(q)$ and therefore requires, respectively, cut $j=0$ or $j=u$ with the old label. Both ends cannot require the same extreme of a singleton run, because the two outside neighbors would then be the same tree.

Normally traverse successive rows in alternating directions. If at least two rows are present and the endpoint directions do not match this alternation, traverse the first two rows together. Starting at one extreme, in each layer go from the old label of the first row through both cliques to the old label of the second row, swapping the roles of the two rows in the next layer. If the old labels at $h$ differ, the rows differ only at $h$, and the two disjoint label sets in a layer form one clique. If the old labels agree, the two cliques have the same labels. Starting from the old label, visit the other labels of the first clique, cross at the last label to the corresponding label of the second clique, and visit its remaining labels back to the old label. A singleton is crossed directly. Since there are an odd number $u+1$ of layers, this joint traversal starts at one extreme of the first row and ends at the other extreme of the second row, reversing the direction once relative to the alternating scheme. Process the remaining rows as usual. This argument includes exit-free segments.

\paragraph{Nonmiddle runs.}
For a run of non-$M$ rows using $L_0$, traverse the cliques row by row, matching the last label of each clique to the first label of the next. Inside a clique the first and last labels must differ. A boundary adjacent to an $M$ row is fixed to $L_0$, whereas another non-$M$ boundary is free. With at least two rows, three labels suffice for any pair of boundary constraints. For a singleton, at most one adjacent $M$ row leaves the label at $h$ unchanged, so the constraints can again be met. Every join between runs changes only the original head. Undo the compression operations in reverse order.

\paragraph{Endpoint constraints.}
If the prescribed path $P$ of $A$ crosses a deletion, the old tree must use the crossing direction. If $P$ does not cross the deletion, it prescribes neither deleted vertices nor anchor arcs. In $B$ every arc of $R$ is retained. In $C$, if the first row is an $M$ row, use only an extreme cut: the number of added departures from the reference along $R$ is either zero or even. For a consistently oriented long reference cycle, the virtual reference arc must be selected. Otherwise its head would take the reverse arc from the next vertex, which still uses its own reference arc, creating a two-cycle. The anchors and all deleted exits are nonreference, so changes among these labels do not move the missing reference arc. In a two-cycle segment of $B$, an extreme expansion retains exactly one arc of each restored pair. If $S$ reaches a deleted cycle vertex after removing $R^-$, it first reaches an attachment vertex. Both attachment vertices are cycle vertices and are mutually reachable in the compressed graph, so both are reachable from $S$; the restored vertices therefore lie below $s$. Witnesses for the original retained cycle vertices also project, because the operation never merges $R^-$ with $S$.

\section*{5. Events, keys, and local rearrangements}

\paragraph{Meaning of the coordinates.}
Each subproblem assigns to a tree the key $c+\sum w(\text{parent arc})$ by embedding it into the original trimmed instance through a fixed, valid extension. Absorb fixed heads into the constant $c$ and retain the label and weight of every arc whose tail is projected. In $H$, label the forced arc $z\to r$ by $e$, so that no output event changes the original root. For a product, first choose a base tree in each factor. When solving one factor, fix all the others and use the weight of the whole base tree minus the contribution of the active factor. Process the factors one at a time, then reconstruct the keys of the product from its first tree and event stream. The factors may reuse the direct-address table without relying on addresses left behind by earlier factors.

For a chain compression, the canonical extension gives every deleted vertex the same parent direction as $x(q)$ and retains the old label at $h$. For an $M$ row this is cut $0$; for other rows the extension is unique. It suffices to add the combined weights of the restored left or right arcs to the two corresponding labels of $x(q)$. On restoration, begin with this known old key and compute the new keys from local parent-arc differences. The canonical extension is for numbering only: a compressed flip may change many original heads. Section~4 provides the actual one-head flips. The canonical extension of a parallel group simply keeps its original representative. The key domains of $D$ and $H$ are disjoint. Before a local replacement, save the old pointers that will be needed and then update the address table. Keys of invalid assignments are never used as a validity test.

\paragraph{Representation.}
Each tree on a path occupies a slot holding only its key, two physical ports, and records pointing to adjacent slots. Each event edge stores the arc label on each side of the event. Its head is determined by those labels. The edge has an entry in the doubly linked index list for each of its two labels, so it can be inserted or removed in constant time. For each recursive graph, store complete parent-arc arrays only for the two endpoints. These arrays use dense local indices, with cross-level correspondence carried by arc-label pointers. The paths for $D$ and $H$ have separate label indices. To merge them, concatenate their circular doubly linked lists with sentinels, changing only a constant number of pointers per bucket. Temporarily separated pieces continue to share the original path's index, with edits only at actual cut boundaries. There is no need to relabel individual events. An event stores only global arc labels and physical pointers; the current level's label table recovers the head, weight, and index-list header. When moving across graphs, scan the current label table to update the correspondence, entering only changed items when undoing a compression.

To locate all maximal runs using a label $a$, use the two sides of every indexed event for $a$ and the path endpoints. From each boundary, walk inward from its $a$-side to the next boundary involving $a$ or to a path endpoint. Mark visited slots to avoid enumerating a run twice. This also works when the interior of a run contains no event for $a$. If the whole path has no event for $a$, inspect only the first tree to decide whether a run exists. Enumeration costs $O(1+\#\{\text{rows using }a\})$, without sorting indexed events in path order.

In Section~4, parent changes at the two attachment vertices give precisely the boundaries where the path enters or leaves the middle rows, so the same method locates all $M$ runs. Outside $M$, only runs using $L_0$ need expansion. Scan runs using $L_0$ or $R_0$ also to recognize anchor labels inside $M$. To bound the cost of scanning $R_0$, observe that if the compressed cut lies to the left of $p$, or at or after $b$, the two anchors are on the same side and replacing $R_0$ by $L_0$ gives an injection. If the cut falls in $q,\ldots,b-1$, retain $R_0$ and move the cut to an $M$ row; there is no other exit in the interval, and at most three rows map to any one row. Thus the number of scanned rows is $O(1+\Delta t)$, where $\Delta t$ is the number of trees added by the restoration. For an exit-free segment scan only $M$. For adjacent $M$ rows using neither anchor, equality of their labels at $h$ can be recognized by checking whether their connecting event changes $h$.

Every processed $M$ row adds at least $u$ slots. Restore an exit-free segment layer by layer in time linear in the number of new slots. A window with exits has constant size, and expansion of non-$M$ cliques is also charged to the new slots. Each restoration updates adjacent keys by the difference of the arc weights at the changed head. In an endpoint tree only deleted vertices, attachment vertices, and the head $h$ can need edits. All restorations together cost $O(\text{size deleted}+\sum\Delta t)$. Extend the two endpoint arrays into the original slots or into arrays allocated once for the level, rather than copying an entire tree for each reinserted vertex. After a split, the new endpoints come from child-path endpoints, immediate neighbors of those endpoints, or explicitly supplied splice trees. Update the arrays directly rather than trying to invert tree keys.

\paragraph{The few nonlocal operations.}
Maintain a binary concatenation tree for the path, with the physical slots as leaves. Each internal node holds only its two children, its parent pointer, and an orientation bit; it stores no subtree size, interval endpoints, or event order. Record the two outer ports separately. Reversing a subtree changes one orientation bit; concatenation adds one root. Finding the global orientation of a given leaf or cutting the path next to it requires only its parent chain. A cut keeps the induced topology on each side and suppresses unary nodes, so it does not increase height. Physical ports change only where paths are actually detached or joined.

To replace a consecutive run of length $a$ by a longer run of length $b\ge a$, traverse the run from one end using its physical ports. Distribute the replacement sequence evenly among the $a$ old leaves, substituting a small balanced tree in place of each leaf. Attach the first end of the replacement tree to the port through which this traversal entered the old leaf. Each old leaf has intrinsic left and right ports. Entering on the left installs the replacement in forward order; entering on the right installs it in reverse order. No ancestor data change, and the method does not require the global orientation of the run. This takes $O(a+b)$ time and increases the height by $O(1+\log(b/a))$. In a chain restoration the ratio is bounded by the square of one plus the size of the deletion; in a parallel restoration it is the number of copies; the ordinary forward pass through a ladder at most doubles the length.

Section~3 of the endpoint construction uses only a constant number of global orientation queries and cuts on a long path. All single-copy gaps of the path for $D$ remain in their original order in the part going forward along $Q$; the other parts consist only of rows of $L$. When needed, detach and rebuild the first run $S$ as a whole. The forward pass through each outer run uses one copy of each reserved row and two copies of the other rows, and can be rewritten locally starting from either physical end. The return pass and the rebuilt first-run order have total length $O(\ell)$ and can be stored in explicitly balanced trees. Changing tracks detaches one other outer run and reverses the transit between the two gaps. When changing the starting point is allowed, the prefix reversal also requires only a constant number of cuts. Global orientation is needed only at the ends of the whole path and at the run involved in that particular track change or prefix reversal. At ordinary outer runs, either copy can serve as the single-copy attachment; the return pass determines the reserved copy independently of the orientation of the forward pass.

The height remains $O(1+\rho)$. Local expansions charge their height increases to the variable dimensions removed by the compression. Each genuine split adds only a constant number of levels to the part of the old path that is kept, and each new independent explicit sequence has height $O(1+\log t)=O(1+\rho)$. Along any ancestor chain of an old path, the variable dimension strictly increases at each genuine recursion step toward the outer instance. The bounded number of preprocessing operations at the same dimension can be treated together; see Section~10. Thus the constant number of cuts and orientation queries at each split fit within the linear graph-scanning budget.

\section*{6. Searching only the rows relevant to the splice}

Let \(J\) be the graph obtained from \(D\) by fixing \(f\). We continue to identify its trees by the original arc labels after trimming. Its flip graph \(\mathcal F(J)\) is precisely the row graph \(L\). Let \(K\) be the number of vertices plus the number of arcs of the current digraph. A splice needs only the first and last rows, the prescribed seam, and a small number of adjacency relations. We first build an \(O(K)\)-size subgraph of \(L\) that preserves one-vertex separation and the parities of simple paths between the relevant vertices. We then scan the \(\ell\) occurrences of \(f\) in the path of \(D\). The combined cost is \(O(K+\ell)\); we do not recursively find a Hamilton path of \(L\).

\subsection*{6.1. Consecutive cut vertices are joined by bridges}

The cut vertices of \(\mathcal F(J)\) occur along a single path, and consecutive cut vertices are joined by a bridge. There may be no cut vertex, or only one. Thus at most two blocks are not bridges. This conclusion uses only the cut-vertex structure from Section~1 of the existence proof.

Use the two root-starting tracks defined in Section~7 below. Write \(T_i\) for the cut tree whose first arm has length \(i\). Suppose \(i<j\) and both \(T_i\) and \(T_j\) exist. Let \(a,b\) be the endpoints of the first and second arms of \(T_i\), respectively. The first track can continue at \(a\), so \(a\) has exactly one arc to an unvisited vertex of that track. Any alternative incoming arc at \(b\) must be \(a\to b\); hence the next vertex of the track is \(b\). The second arm remains nonempty when \(b\) is removed from it, and \(T_{i+1}\) exists. The two trees differ only at \(b\). The head \(b\) has exactly these two incoming arcs: its predecessor on the second track likewise has a unique forward arc, with labels counted individually.

If \(b\) chooses the new arc, the second arm of \(T_i\) is active and its first arm is wholly default. If \(b\) chooses the old arc, the first arm of \(T_{i+1}\) is active and its remaining second arm is wholly default. Thus the only flip of \(b\) in the entire graph is the edge \(T_iT_{i+1}\). This edge is a bridge. Deleting any cut vertex leaves exactly two components, so all remaining blocks occur at the two ends of this bridge chain. If there is no cut vertex, the connected graph is a single block, with the one-vertex case handled directly.

All flip edges at one head \(h\) lie in the same block. For any row \(Z\), every such edge has at least one endpoint not using the choice of \(Z\) at \(h\). The rows not using that choice induce a connected graph: they are the trees of the digraph obtained by deleting that arc. If two flip edges at \(h\) lay in different blocks, a separating cut vertex \(Z\) would contradict this connectivity. On any odd cycle, some head changes an odd number of times and therefore has at least three usable incoming arcs. Conversely, three usable incoming arcs at a head give a triangle. Delete the head, take a rooted tree of the reachable vertices (including the three candidate parents), attach the head, and extend to a spanning tree; then change its incoming arc to either alternative.

In the absence of cut vertices, choose a triangle at any head with at least three usable incoming arcs, if one exists. Otherwise choose a cut vertex and find one such head on each of its arms, wherever possible. The edges changing a head are confined to its active side together with the cut vertex, and each side has at most one nonbridge block. Hence every nonbipartite block is represented by a triangle. Only a constant number of graph scans are needed.

\subsection*{6.2. Adding bypasses only for the designated rows}

The required rows include the last tree \(q\) of the \(D\)-path, the seam projection \(X\) when relevant, and the first tree \(Y\) if it belongs to \(L\). In the third-parent case of Section~7, replace \(q\) by its one-flip image and use the unrestricted-start return-path construction there. Choose one required row as a base tree. Connect it by parent-before-child shortest flip paths to the other required rows and to one vertex of each selected triangle. Add the triangle edges. If there is no auxiliary part, simply traverse each doubled segment in a zigzag. If the first row is allowed to change, include all its neighbors in \(L\), and also include all neighbors of \(q\) if the one-segment case may reverse the order. These neighbors can be found by scanning incoming arcs and testing ancestry. The resulting connected graph \(B_0\) has \(O(K)\) vertices and edges: there are only constantly many shortest paths, and a tree has at most \(K\) neighbors. For each edge store the actual incoming labels at its two ends.

Choose a spanning tree \(F\) of \(B_0\). Here \(F\) denotes this spanning tree, whereas \(\mathcal F(J)\) denotes the full row graph. Traverse \(F\) by depth-first search, maintaining the current row \(Z\), its outgoing tree degrees, its leaf list, its selected arc labels, and its key. Each forward or backward traversal changes one head. At each \(Z\), add bypasses connecting all \(F\)-neighbors that lie in the same component of \(\mathcal F(J)-Z\). This preserves every one-vertex separation between vertices of \(B_0\). For \(Z\in B_0\), each component of \(F-Z\) has exactly one \(F\)-neighbor of \(Z\); for a deleted vertex outside \(B_0\), \(F\) already suffices. All added edges are genuine flips, so a genuine separation cannot disappear.

If trimming leaves only the root, there is no bypass to add. Otherwise take a leaf \(a\) in \(Z\) and change its parent to obtain a neighbor \(A\). For any other flip \(Z\to Y'\) whose new arc has tail different from \(a\), \(Y'\) and \(A\) can be joined while avoiding \(Z\). Identical flips need no link. Two different flips at the same head are joined by the third edge of a triangle. At different heads the two changes can be made simultaneously: a cycle would require the tail of the other new arc to lie in the subtree of the leaf \(a\). Add the two-edge bypass through the double change, and include \(ZA\). Calculate the key of each proved-legal double-change row with constantly many group operations.

If there are at least three leaves, choose one change at each of three different leaves. Two leaf changes can conflict only when their new arcs point to one another. Thus at most one of the three pairs lacks a bypass, and every \(F\)-neighbor can connect to at least one of these three representatives. If there is only one leaf, \(Z\) is a chain; no legal flip has its new tail at its last vertex. With two leaves, the same construction works whenever their alternatives can be chosen not to point to one another. Store at each head the first three different tails and the first two labels at each of those tails, so a choice that avoids the opposite leaf and differs from the current label can be found in constant time.

We are left with two leaves whose alternatives all point to one another. If some root arc is unused, its flip neighbor joins the two leaf-flip neighbors without passing through \(Z\). At most two root arcs are used, so testing the first three input root arcs suffices. Otherwise the root has precisely two outgoing arcs in the trimmed graph, and \(Z\) consists of two arms. Precompute the two tracks of Section~7. During the traversal of \(F\), maintain for each track the number of its arcs not currently chosen by \(Z\). If a whole track is chosen and its endpoint is not a leaf, that endpoint has at least two arcs to vertices not visited along the track. Of two pre-stored candidates, one is unused in \(Z\). Its tail is not a leaf and its head cannot be an ancestor of its tail, so its flip neighbor again joins the two leaf-flip neighbors.

Otherwise both arms of \(Z\) are prefixes of the tracks: the first failure to continue along either track can occur only at its endpoint. The criterion in Section~7 then shows that \(Z\) is a genuine cut vertex. A flip on either side has its new tail at the opposite leaf. Flips with the same tail can be joined through the neighbor obtained by changing the incoming arc at the other arm's terminal leaf, using the triangle or double-change bypass above. Thus we add only \(O(1+\deg_F Z)\) edges for each \(Z\), and the total is linear. The existing direct-address key table supplies temporary marks to identify equal rows. After assigning local vertex numbers, two counting-sort passes on edge endpoints remove duplicate edges.

\subsection*{6.3. Simple-path parity and doubled segments}

For two distinct vertices of \(B_0\), the entry and exit of each block along their actual block chain already occur in \(B_0\), since \(B_0\) has a path joining the two vertices. If a block along the chain is nonbipartite, its entry and exit and the vertices of its selected triangle cannot be separated pairwise by any third vertex. The bypass construction preserves that property and therefore keeps them in a single block, where either path parity is possible. If every block along the actual chain is bipartite, the parity of a simple path is unique in the full graph and is retained by a surviving path in the subgraph. At coinciding endpoints we use only the zero-length path.

Use the event index for \(f\) to scan its \(\ell\) rows in the path of \(D\), recording the maximal consecutive segments, their internal order, and their external ports. Add to the sparse graph every segment that it touches, including all original edges along that segment; call the resulting connected graph \(M\). Traverse omitted segments in advance by a rung-by-rung zigzag, incorporating them into the neighboring single-copy portions as longer traversals. Both ports are still genuine single-copy states. Either copy of a neighboring row can meet a port, and reversing the traversal reverses that whole portion. If \(Y\in L\), its first segment and the last segment are retained, so the distinction between one segment and several does not change. If \(Y\notin L\), the prefix still starts with the original first tree and there is no first-copy constraint.

Run the splicing algorithm of Section~3 of the existence proof in \(M\). Adding genuine edges to the sparse graph preserves its correct one-vertex separations and parities between vertices of \(B_0\). After contraction of the external segments in the Menger test, a separating vertex \(t\) must lie in the first segment, because that segment alone already joins the two terminal sets. It separates \(Y\) and \(q\) in \(M\) as well. The \(B_0\)-path between these vertices must contain \(t\), so \(t\in B_0\), and the bypass property implies that it also separates them in \(L\). In the concluding detour test of that section, when the seam index satisfies \(b<t\), it suffices to ask whether \(Y\) reaches \(q\) in \(M-X\). A surviving path passes through \(t\); its prefix up to \(t\) supplies the required edge or external chord across \(b\). In the one-segment case \(t=q\), with \(q\) understood here as its row index. All immediate neighbors of \(Y\) were included, so the failure criterion for a permitted start set \(W\) is retained. Compute the outside components in \(M\).

All graph operations used here take linear time. Obtain the block-cut tree by depth-first search and follow the chain of blocks between the endpoints. Inside a block use any simple path unless its parity must be specified. In the latter case, in one nonbipartite block find an odd cycle, run two unit vertex-capacity augmentations to join the distinct entry and exit to that cycle disjointly, and truncate each joining path at its first cycle vertex. Choose the side of the odd cycle giving the required parity. A joining path of length zero is allowed. The test for two vertex-disjoint paths in Section~3 also uses at most two augmentations; on failure a separating vertex is obtained from residual reachability. For external chords, mark the last occurrence of every component outside the first segment along the chosen row path. During a forward scan, at an occurrence jump to the last occurrence of that component, then find one connection in its graph of contracted segments. Each component is used at most once. This gives \(O(K+\ell)\) total time, charged only to the \(f\)-rows and connection data actually needed.

\subsection*{6.4. Stand-alone parity paths with short words}

The construction also yields a separate algorithm: given a constant number of trees of \(J\), find all attainable simple-path parities and corresponding witnesses between each pair, using \(O(K)\) time and space with words of \(\Theta(\log(2+K))\) bits. This does not require the \(D\)-path, the group table, or the doubled-segment processing of Section~6.3. It remains to explain how to merge equal rows of Section~6.2 in linear time without the group table.

Each vertex lies on one of constantly many parent-before-child shortest paths from the same base tree, or differs from a vertex of one of those paths at constantly many heads. Along an original shortest path a head changes at most once. First merge the vertices of \(B_0\). During traversal of \(F\), record for each added vertex its original path, prefix length, and small list of corrections, and merge again. Each description involves at most \(c=3\) corrections: triangle vertices or neighbors included in \(B_0\) need at most one, and a bypass adds at most two. Each bypass vertex is described relative to the current spanning-tree vertex, not recursively relative to a previous bypass vertex.

Bucket the vertices by the number \(r\) of heads at which they differ from the base tree. For each original path store the change step and new label of every head. A vertex described from step \(i\) satisfies \(|r-i|\le c\), and \(r\) is computed by inspecting the corrections. In bucket \(r\), take step \(r\) of each original path as its reference, or the last step on a shorter path. A vertex differs from its own reference at at most \(2c\) heads, found from its corrections and the at most \(c\) nearby events. Sweep the buckets in increasing order, maintaining the reference arrays and doubly linked lists of differing heads for each pair of references. Each reference changes at most once between buckets, giving total cost \(O(K)\).

For each vertex choose the least-indexed reference from which it differs at at most \(2c\) heads. Only references differing from its own reference at at most \(4c\) heads can qualify. The short difference lists can be merged and checked directly. Encode the vertex by \(r\), its chosen reference index, and the at most \(2c\) differing heads in sorted order with their actual labels. Two such encodings agree exactly when the vertices agree. A constant number of radix-sort passes suffices. This short-word claim applies only to the stand-alone parity problem; the main algorithm still uses the group table of Section~2 to locate slots in the \(D\)-path across recursion levels.
\section*{7. Endpoint selection and recursion order}

\paragraph{Finding the cut vertices first.}
To test for cut vertices of \(\mathcal F(J)\), remove unusable arcs and contract forced arcs in \(J\), retaining every remaining label. Do not first shorten the bidirectional chains or remove parallel copies. If a cut vertex exists, Section~1 of the existence proof implies that the root of the trimmed graph has exactly two outgoing arcs, and the cut tree consists of two default arms. Starting independently with each of these arcs, follow a track as long as its current endpoint has exactly one outgoing arc to a vertex of that track not yet visited. Count labels individually and stop when the count is not one. At every nonterminal vertex of an arm in a cut tree, only the default successor can be a forward choice, so each arm is a nonempty track prefix.

Let \(a\) be the number of nonroot vertices in the trimmed graph. Scan prefixes of the first track, maintaining the least position on the second track of any vertex among the first \(i\) positions of the first track; a vertex absent from the second track has position infinity. The two tracks have disjoint prefixes of lengths \(i\) and \(a-i\) whose union is all nonroot vertices if and only if both prefixes exist and that least position exceeds \(a-i\). Conversely, given such a split into two nonempty prefixes, outgoing arcs at any nonterminal vertex can only point backward along its own arm or forward to its default successor. Each arm's terminal vertex has an alternative parent, which must be the opposite terminal vertex. Either arm can therefore be active, but not both: if both were active, the last active vertex on each would receive its parent arc from the other arm's endpoint. After the default tree is removed, the two sides cannot meet in a single flip. These and only these candidates are cut vertices, and the scan is linear. For a given tree \(Y\), store its first nondefault position on both tracks; this determines in constant time on which side of each cut vertex \(Y\) lies, or whether \(Y\) is the cut vertex itself.

\paragraph{Mode B.}
As in Section~4 of the existence proof, take a nonreference root arc \(e\), and let \(f\) be the reference incoming arc at the same head. Preprocessing ensures that \(e\) is not forced and that \(D\) has trees; \(d=\ell\) because each head has at most two choices. Evaluate \(B(D)\) once and, when \(H\) is nonempty, evaluate \(B(H)\) once. The suffix mark for \(H\) is determined directly by whether \(v\) lies on the reference path or on a reference cycle. The two optimal rows have the same number of nonreference choices in their binary coordinates, so their Hamming distance is even. The parent-before-child changes between the two rows give an even path in time linear in the input graph size. If \(e,f\) are parallel, lift the order directly. No provisional call for a different endpoint in \(H\) is needed.

\paragraph{Mode C: an extra root arc into \(R\).}
Give such root arcs priority. Again \(d=\ell\). If the arc is a parallel copy, remove the copy and lift the order inductively. Otherwise follow Section~5 of the existence proof. If \(H\) is nonempty, first call \(A(H)\) once to determine a seam row \(Y\). All cycle arcs remain usable in \(D\), and some cycle head \(h_0\) has at least three incoming choices. We want to obtain the \(D\)-path only once, with an endpoint \(W\) that omits exactly one cycle arc and from which \(Y\) is attainable by simple paths of both parities. If \(H\) is empty, the sole endpoint condition is a root path entering the cycle for the first time and then traversing it to the predecessor of its entry.

If \(\mathcal F(D)\) has cut vertices, Section~6.1 places them on a chain. Fix a flip triangle at \(h_0\). Relative to any cut vertex, the triangle lies on the \(h_0\)-active side together with the cut vertex. If a cut vertex equals \(Y\), or if \(Y\) lies strictly on the side opposite \(h_0\) at some cut vertex, force \(W\) into the far end on its \(h_0\)-side. Otherwise \(Y\) is a noncut vertex in the triangle's block; choose a cut vertex and force \(W\) to its side opposite \(Y\). In either case the \(Y\)-to-\(W\) block chain meets the triangle's block at distinct entry and exit vertices.

Use the forcing rules of Section~5 of the existence proof. Specify the following root path in the trimmed graph and expand it through the forced blocks. If the reference cycle meets both arms, go from the root along the other arm to its end, cross into the cycle segment on the desired arm, and complete that segment. If the cycle lies in the desired arm, it is a default interval \(j,\ldots,k\) with back arc \(k\to j\). Find a path to \(k\) avoiding \(j\), stop it at the first visit to \((j,k]\), and then go around the cycle up to the predecessor of this entry. If the cycle lies in the other arm, go to the end of that other arm and cross into the desired arm; on the target side, the cycle's arm is wholly default. If there is no cut vertex, at least two cycle vertices can be first entrances to the cycle. If \(Y\) has a unique missing cycle arc, choose an entrance different from its head; otherwise choose any entrance. This guarantees \(W\ne Y\), rather than treating the zero-length path as admitting either parity. Call \(A(D)\) once with the specified path, and use Section~6 to select the parity.

\paragraph{Mode C: an extra root arc into the cycle.}
Choose this case only when there is no extra root arc into \(R\). Compute \(C(D)\) as in Section~5 of the existence proof and use the actual incoming arc \(f\) of its last tree. If the first and last trees both use the same reference cycle arc entering that head, prescribe in \(H\) the spanning path specified in the existence proof. In that case the projection of the resulting seam differs from the first tree of \(D\) only at an even number of heads on \(R\). Otherwise an ordinary seam suffices. In either case call \(A(H)\) at most once if \(H\) has trees; otherwise simply traverse the doubled segments in a zigzag.

\paragraph{Preselecting a root-to-\(z\) path.}
In mode \(A\), suppose \(f\) is the arc of \(P\) entering \(v\), and let \(P_0\) be the prefix of \(P\) through \(z\). For a prescribed seam, choose in the graph with \(f\) fixed a simple root-to-\(z\) path \(B_0\) whose common prefix with \(P_0\) is shortest. Process the vertices of \(P_0\) from last to first. Follow reverse arcs through unmarked off-path vertices, recording the greatest index on \(P_0\) attainable with only off-path internal vertices and the corresponding next vertex. Give on-path vertices their own indices. Find the earliest index \(i\) with a nondefault arc leaving the \(i\)th path vertex for a vertex of label larger than \(i\). Use that arc, the recorded successor chain, and the remaining suffix of \(P_0\). Any different simple route produces such a candidate at its first return to \(P_0\); if there is no candidate, \(P_0\) is unique. Apply the first-intersection construction of Section~2 of the existence proof once to turn \(B_0\) into a prescribed path for \(A(H)\).

\paragraph{Mode A: \(P\) is not spanning.}
After preprocessing, greedily extend \(P\) until no extension is possible, and choose an extra root arc \(e\). If the graph already has the special form at the end of Section~7 of the existence proof, with \(P\) as the main chain and two mutually pointing singleton arms, use the first construction of its Section~6 directly. Otherwise call \(A(D,P)\) once and take \(f\) from its last tree. If the first tree is outside \(L\), or changing the parent at \(v\) does not affect \(P\), use the ordinary return-path construction with the last tree's root-to-\(z\) path to obtain a seam. Otherwise use the preselected \(B_0\). If \(B_0\ne P_0\), the seam projects outside the allowed set \(W\) of trees containing \(P\), and cannot be the first tree's unique \(W\)-neighbor. Such a neighbor exists by the deepest outside leaf argument.

If \(B_0\) is unique, every seam projection preserves it. A failed splice forces the projection to be the unique \(W\)-neighbor and a cut vertex separating the first and last trees. In the one-segment case, if the last row is in \(W\), retry with \(Q\) reversed and the same seam. Section~7 of the existence proof needs only these two failures to conclude either that \(P\) can be extended or that the graph has the two-singleton form already checked. For one segment \(\ell=d\), so the two attempts are still paid for by \(O(\ell)\) plus a linear graph scan.

\paragraph{Mode A: \(P\) is spanning.}
Number \(P\) as \(0,\ldots,n\), choose an extra root arc \(e=0\to v\), and write \(f_0=(v-1)\to v\). If some head after \(v\) has at least three incoming choices, first test for cut vertices with \(f_0\) fixed. If \(v\) contracts into the root, \(P\) visits the \(U\)-arm and then the \(B\)-arm at every cut vertex. Check whether some cut vertex has every alternative tail into \(v\), apart from \(e,f_0\), on \(U\). A tail in \(0,\ldots,v\) disqualifies the candidate; otherwise it suffices to compare the maximum position of an alternative tail along \(P\) with the endpoint of \(U\). An empty set passes the test. A successful test triggers the special branch of Section~8 before any call for the \(D\)-path.

Otherwise call \(A(D,P)\) once. If its last tree does not use \(f_0\), choose \(f\) from that last tree and attach an ordinary auxiliary endpoint. If the last tree \(q\) uses \(f_0\), check whether it can instead use a third arc \(g\). If so, write \(Z\) for the tree so obtained and use \(g\) for the decomposition. Neither endpoint of the \(D\)-path uses \(g\). If \(H(g)\) is nonempty, obtain an ordinary seam projection \(X\). Within \(L(g)\), take a parent-before-child shortest path from \(Z\) to \(X\); contract the maximal \(g\)-segments of \(Q\), take a simple quotient path, and expand it using one contiguous interval in each visited segment. Locate its rows in \(Q\) by their keys.

Reserve the zeroth copies on this path. Traverse \(Q\) forward, using only first copies on the reserved intervals and crossing the rung at every other doubled row. Every doubled segment is preceded and followed by single-copy states, so it can be oriented independently. After arriving at \(q\), move directly to \(Z^0\), which is just \(q\) with \(e\) in place of \(f_0\). Follow the reserved path to \(X^0\) and enter \(H(g)\). This works also when \(Z=X\). In particular, it neither rotates the last portion of \(Q\) nor temporarily removes \(q\).

If the third arc cannot be inserted and every head after \(v\) has at most two incoming arcs, call \(C\) directly in \(H\), avoiding a provisional \(A(H)\). In any of these branches, an empty auxiliary part simply allows a segment-by-segment zigzag.

The remaining case has a higher-indegree head after \(v\), no legal third-arc change at the last tree, and a nonempty auxiliary part. Use the preselected \(B_0\). On failure, Section~8 of the existence proof gives an entry cut vertex \(T\) before the first nonbipartite block of \(L\), with \(Y\) on its \(B\)-active side and that side together with \(T\) bipartite. If \(v\) contracts to a vertex on \(U\), a root-to-\(z\) path that first follows \(B\) and then crosses into \(U\) departs from \(P_0\) earlier than any path leaving the contracted root through the first vertex of \(U\). This follows because the root block is a prefix of \(P\) and has just two outgoing arcs. The chosen seam must therefore lie on the \(U\)-side, a contradiction. If \(v\) contracts to a vertex on \(B\), the higher-indegree head supplies a triangle on the bipartite side, again a contradiction. If \(v\) contracts into the root, use \(T\) for one segment or the separating cut vertex from the failed splice for multiple segments. The last tree is \(U\)-active with \(B\) default. Since no third arc can be inserted at the last tree, every alternative tail is in \(U\). Thus the special-branch test would already have succeeded, the final contradiction.

\section*{8. Direct chain orders and the special branches}

\paragraph{The chain order.}
The construction of Section~6 of the existence proof adds the heads of the default chain \(0,\ldots,p\) from right to left. Write \(Q_i\) for the chain order of positions \(i,\ldots,p\), with \(Q_{p+1}\) consisting of one row. The order \(Q_i\) begins with \(Q_{i+1}\) unchanged and then traverses the additional rows in reverse. In \(Q_{i+1}\), the earliest row in which a back arc \(j\to i\) can be chosen is therefore \(\lvert Q_{j+1}\rvert+1\); an extra root arc is available from the first row. Store all suffixes in a shared append-only event array with indexed access, retaining only the length of each suffix. Bucket alternatives by their first available row, omitting those beyond the end of the suffix. Scan forward from the first nonempty bucket, activating labels at their first rows, traversing the clique of available labels at each row, and making the last label of a clique the first label in the next clique. Transitions between rows reuse the old suffix events. To append the new traversal in reverse, read its event records backward. Every scanned row yields at least one added row, giving linear time in the number of arcs plus the number of rows. Clear only the buckets actually used.

\paragraph{Successful pretest with an alternative arc.}
Use the notation \(s<v\), \(U\), and \(B\) of Section~8 of the existence proof. In \(D\) the forced prefix is \(0,\ldots,s\); one arm is \(s+1,\ldots,v\) followed by \(U\), and the other is \(B\). Let \(b\) count the \(B\)-active side together with the default tree \(T_0\), and let \(r_1=d-b\) count the other active side. We need the \(b\)-row path from \(P\) to \(T_0\), without solving for an entire path of \(D\) or \(L\) only to recover this prefix.

Use the endpoint \(a\) of \(U\) as an auxiliary vertex. Fix every head of \(U\) except \(a\) to its default choice; at \(a\) retain its default arc and one arc from the end of \(B\). Such an arc exists, because every alternative at this head must come from the opposite arm's endpoint. Keep all actual labels on \(B\), and fix the remaining main-chain heads to default. After contracting fixed heads, prescribe the root path through \(a\) and then along the portion of \(P\) traversing \(B\). The auxiliary graph has exactly \(b+1\) rows. The sole additional row has only \(a\) nondefault and has \(B\) wholly default. It is a leaf of the flip graph, since only restoring \(a\)'s default choice can leave it. An \(A\)-call starting at the prescribed tree \(P\) must finish at this leaf. Remove the leaf and its key entry to obtain the desired \(b\)-row order. All retained labels are original, so this auxiliary graph imposes only a coordinate restriction of \(D\).

With \(B\) held default, treat its endpoint's cross arcs as extra root arcs and use the chain order to append the other \(r_1\) rows after \(T_0\). The chain contains \(O(1+\rho(D))\) arcs. In fact the alternatives on the extended arm are usable in \(D\): use a path from the end of \(B\) into \(U\), activate \(v\), and then successively activate the earlier heads. By the last paragraph of Section~8 of the existence proof, the first vertex of the extended arm can be made active, and the last row must use an alternative \(g\) at \(v\). Only now form \(L(g)\), and make one call \(A(H(g))\) if the auxiliary part is nonempty. There is no preliminary call to \(A(D)\).

\paragraph{Successful pretest without an alternative arc.}
Here \(d=\ell\). Call \(A(D,P)\) once and use its prefix up to \(T_0\) as the prescribed arm order of the second construction in Section~6 of the existence proof. Build the order directly using that construction. An \(O(t)\) cost is affordable because \(t\ge2d\). The first construction is used by our algorithm only with two singleton arms, and hence with at most three layers; scanning all chain labels once per layer suffices for it. We next explain how the second construction avoids a product of the layer count and the main-chain length.

Write \(p=v=t_0\), where \(t_0\) is the attachment of \(U\) to the main chain and \(B\) attaches at \(s<p\). If \(s=0\), the parts are independent. Otherwise construct the arm layers \(V_1,\ldots,V_\lambda\) in the order specified in the existence proof: traverse the \(U\)-active side in reverse to the default layer, then traverse the \(B\)-active side. Let \(u_0\) be the index of the default layer. The \(i\)th vertex of \(U\) first has effective position \(t_0\) at layer \(u_0-\lvert Q^U_{i+1}\rvert+1\); for the \(j\)th vertex of \(B\) the threshold is \(u_0+\lvert Q^B_{j+1}\rvert\). If a threshold exceeds \(\lambda\), that vertex never has effective position \(t_0\). Bucket the arcs from the arms into the low positions \(1,\ldots,s\) by their thresholds \(\tau\). In the high positions \(s+1,\ldots,p\), all nondefault rows belong to the set \(J\) of the existence proof: the last active head must be \(p\), using \(0\to p\).

Build the odd and even groups in order. In an odd group the largest active low head may choose a label with actual tail on the main chain above \(s\), or an already active odd-threshold label. In an even group it may choose only an already active even-threshold label; treat those labels as extra root arcs, with all other tails above \(s\) temporarily lowered to \(s\). Maintain, for each type, the eligible label list at each head and the largest head \(g\) whose list is nonempty. If no such head exists, an odd group uses only the high rows \(J\), and an even group is empty. Otherwise skip the forced default positions \(g+1,\ldots,s\), scan only the eligible list at \(g\), and scan the full lists at lower positions, running the chain order using the effective tails from the existence proof. The skipped suffix lengths are all the length of the high order, or one when constructing just the low order of an even group.

Every label scanned below \(g\) can be charged to a row of its group. In this branch the original graph is simple and trimmed. Each \(i<g\) has an alternative, every alternative at such a low head has effective tail beyond it, and an effective tail from an arm is at least \(s\). For a head \(i\le g\) and an alternative to be charged, make \(1,\ldots,i-1\) default, use the charged label at \(i\), activate \(i+1,\ldots,g\), and use an eligible label at \(g\) (the charged label itself if \(i=g\)). In an odd group activate all high heads as well, using \(0\to p\) at \(p\). The structure from Section~8 of the existence proof supplies an alternative from \(k+1,\ldots,p\) at each \(s<k<p\), so these choices can coexist. Even if \(g\)'s label originates at a position \(j\) with \(s<j<p\), the interval \((g,j]\) already contains an active head. In an even group activate \(g\) using its temporary root arc and combine the low row with any row of \(J\). The resulting witness rows distinguish the charged labels by their first active head and the label at that head.

Thus the number of scanned low labels in each group is bounded by the group's number of rows plus a constant. All high alternatives can similarly be used in fully active witnesses, so their number is bounded by the number of high rows. The high orders may be reused or rebuilt: every layer really contains every high row with the low positions wholly default. Consecutive layers are joined using their existing one-flip arm events, and zigzagging over a group's Cartesian product costs only its actual number of rows. Removing the all-default row or a common initial segment from a chain order simply skips an existing prefix. The total cost is linear in the current graph size plus \(t\).

\section*{9. Size of the compressed instance}
\label{sec:compressed-size}

Let $G$ be an instance after the preprocessing and compression described above. Write $t=t(G)$ for its number of arborescences, $K=|V(G)|+|E(G)|$, and
\[
  \rho(G)=\sum_{u\ne r}(d_u-1),
\]
where $d_u$ is the number of usable incoming labels at $u$. Labels on parallel arcs are counted separately. Every nonroot head has at least two usable labels, with at most one protected exception in mode~B. Thus $K=O(1+\rho(G))$.

In mode~B, the number of exceptional vertices and ordinary chains is $O(\log^2(2t))$. The total number of incoming arcs at exceptional heads is of the same order, since their indegrees are bounded by two. These arcs include every ordinary outlet. The outlet-free portions of the chains have already been shortened, so
\[
  K=O(\log^2(2t)) \qquad\text{in mode B}.
\]
For modes~A and~C we prove the following bound for any split at a root arc $e=r\to v$. Let $D=G-e$, with usability and dimension evaluated in $D$:
\begin{equation}
\label{eq:compressed-cubic-bound}
  K=O\bigl(1+\rho(D)+t^{1/3}\bigr).
\end{equation}

\paragraph{Failure of an outlet after deletion.}
Let $L$ be the number of ordinary chains plus the number of exceptional vertices; then $L=O(\log^2(2t))$. Every outlet from an ordinary vertex enters an exceptional head. At most $\rho(D)+L$ such outlets are still usable in $D$: charge all but one usable incoming label at each head to its contribution to $\rho(D)$, and charge the remaining label to that exceptional head.

Consider an outlet $x\to y$ that was usable in $G$ but is not usable in $D$. We have $y\ne v$, since a witness for the usability of an arc entering $v$ is a root-to-tail path avoiding $v$, and hence cannot use $e$. Moreover, $y$ dominates $v$ in $D$. Otherwise a root-to-tail witness in $G$, which necessarily begins with $e$, can have that initial arc replaced by a root-to-$v$ path in $D-y$. After erasing repetitions, the resulting walk certifies usability in $D$, a contradiction. All heads of failed outlets therefore lie on one chain in the dominator tree of $D$.

\paragraph{Combining failures at different heads.}
Call one head earlier than another if it is a strict ancestor of the other on this dominator chain. A root-to-tail witness for a failed outlet into $y$ avoids $y$ and every earlier failed head $y'$. Indeed, if the witness visited $y'$ before reaching its tail, replace the prefix ending at $y'$ by a path in $D$ that avoids $y$. Such a path exists because $y'$ is a proper dominator ancestor of $y$. The suffix uses no $e$, so this would contradict failure in $D$.

Choose any one failed outlet at each of an arbitrary set of distinct failed heads. Start with the rooted partial tree consisting of $e$, and process the chosen heads from latest to earliest. For the outlet currently being inserted, take its witness up to the tail. Attach the suffix beginning at the last intersection with the partial tree, then attach the chosen outlet itself. The head is absent from the existing partial tree because witnesses used for later heads avoid it, and it is absent from its own witness. The resulting partial tree therefore remains acyclic and rooted. It can be extended to a spanning out-arborescence of $G$. Consequently, every independent choice of one failed outlet at each chosen head can be realized.

Order the failed-outlet counts of the heads in nonincreasing order. If at least four heads occur, the product of the four largest counts is at most $t$, because different choices fix different incoming labels. Hence the fourth count is at most $t^{1/4}$. The total count outside the first three heads is
\[
 O(Lt^{1/4})=O(t^{1/3}).
\]

\paragraph{Pairwise comparison of the first three heads.}
Fix two of the first three heads, $y_1,y_2$, with $y_1$ earlier than $y_2$, and let $U$ be the vertices reachable from $r$ in $G-\{y_1,y_2\}$. Every ordinary chain that sends failed outlets to both heads lies entirely in $U$. To see this, take a witness for a failed outlet from that chain into $y_2$. It reaches an outlet tail while avoiding both heads. The bidirected chain then gives reachability of all its vertices in the same graph.

Suppose $U$ contains at least $a$ distinct tails of failed outlets into each of the two heads. Choose a rooted out-tree of $G[U]$ and order its vertices with parents before children. Delete its last $\lfloor a/2\rfloor$ vertices. The remaining tree contains at least $\lceil a/2\rceil$ choices of tail for each of the two heads. Choose one failed outlet from each of a pair of such tails and add both to the remaining tree. Since both heads lie outside $U$, this gives a rooted partial tree.

Each of the $\lfloor a/2\rfloor$ deleted vertices still has at least two choices in a completion of this partial tree. More generally, imposing a rooted partial tree does not remove any usable label at an unfixed head: start with an arborescence containing that label and install the prescribed parent arcs in parent-before-child order. The already installed path from the new parent to the root prevents a cycle, and the procedure never changes the unfixed head. The graph of completions is connected by the same parent-before-child exchange argument. A spanning tree of this exchange graph must use at least one exchange for each deleted head, so there are at least $1+\lfloor a/2\rfloor$ completions. Different selected pairs yield disjoint completion sets. Therefore
\[
  t\ge \lceil a/2\rceil^2\bigl(1+\lfloor a/2\rfloor\bigr)=\Omega(a^3).
\]
The bounded parallel multiplicity now implies that, on the union of ordinary chains that send failed outlets to both heads, the smaller of the two total counts of such outlets is $O(t^{1/3})$.

On each ordinary chain, exempt the head among the first three that receives the largest number of failed outlets from that chain, if there is one. The sum of the two other counts on a chain is at most the sum of the three pairwise minima there. For any pair, its summed minima over chains are at most the minimum of its two counts summed over chains that send failed outlets to both. The pairwise estimate therefore bounds the total number of nonexempt failed outlets by $O(t^{1/3})$, including the outlets to heads outside the first three.

\paragraph{Counting windows.}
Partition each ordinary chain into disjoint windows longer than the absolute bound on an unprotected one-target portion from the compression procedure, allowing a short final window. Every full window contains a protected breakpoint, a surviving outlet, or a nonexempt failed outlet. Otherwise it would have no outlets or all outlets would have the single exempt target of that chain, contrary to compression. The total number of breakpoints is $O(L)$. Thus the number of ordinary vertices is $O(L+\rho(D)+t^{1/3})$. Each ordinary vertex has at most two outlets to the one exempt head, by the multiplicity bound. Arcs between exceptional vertices contribute at most $2L^2$, and arcs from exceptional vertices entering ordinary chains can do so only at their ends. This gives \eqref{eq:compressed-cubic-bound}, since the polylogarithmic terms in $L$ are $O(t^{1/3})$. The bound is for the analysis; the algorithm does not compute tree counts at each split merely to decide which term pays for a scan.

\paragraph{An example attaining the cubic scale.}
Take the default path
\[
 r\to y_1\to y_2\to c_1\to\cdots\to c_a\to v.
\]
Add the reverse of every arc on the subpath from $y_2$ to $v$, the extra root arc $e=r\to v$, the outlets $c_i\to y_1$ for even $i$, and the outlets $c_i\to y_2$ for odd $i\ge 3$. All these arcs are usable. Outlet targets alternate, so the compression cannot shorten the chain by more than a constant factor through its bounded-length, single-target windows. Deleting $e$ leaves only the default arborescence, whence $\rho(D)=0$.

In $G$, the choices along the ordinary chain are determined by a cut between vertices taking their parent from the left and vertices taking their parent from the right. There are $O(a)$ cuts and $O(a)$ choices for each of the incoming labels at $y_1$ and $y_2$; the choice at $v$ has constant size. This gives $t=O(a^3)$. Conversely, use $e$, put the cut in the first half of the chain, and choose independently appropriate tails of opposite parity in the second half for the two heads. These tails are reachable from $r$ via $e$ and the right-hand part of the chain, so all these choices give arborescences. There are $\Omega(a^3)$ of them. Thus $K=\Theta(t^{1/3})$ in this family. This is tightness of the compressed-size estimate, not a lower bound for enumeration algorithms.

\section*{10. Total cost and output}
\label{sec:total-cost}

We charge the time for the previously described implementation, including construction of the sparse seam graph, recovery of compressed solutions, and selection of the required endpoints before recursive traversals are invoked. The charges below are to \emph{actual} recursive calls. In particular, they do not allow a trial traversal to be generated and then replaced by a second traversal of the same instance.

Set
\[
  \Phi(G)=8t(G)-\rho(G)-1
\]
for a nonempty instance, and omit empty instances. The connected exchange graph gives $\rho(G)\le t(G)-1$: along a spanning tree of that graph, each head needs at least one change per new label encountered, and every exchange changes one head. Hence $7t(G)\le\Phi(G)\le 8t(G)$. The balance of an operation means its input potential minus the sum of the potentials of its actual recursive children.

\paragraph{Ordinary root-arc splits.}
Let $c$ be the number of usable labels entering $v$ in $G$. The graph $D$ retains all $c-1$ labels other than $e$, because their root-to-tail witnesses avoid $v$ and therefore do not use $e$. As above, write $d=t(D)$, let $\ell$ be the number of $f$-rows, let $h=t(H)$, and put $\kappa=\mathbf 1_{\{h>0\}}$. The partition gives $t=d+\ell+h$. Set $w=\rho(D)-(c-2)$, and use $\rho(H)=0$ when $H$ is empty.

Fixing the incoming arc of $v$ to $e$ retains every other usable label: changing the parent of $v$ directly to the root does not create a cycle. This class is connected and consists of the $\ell$ copies and the $h$ arborescences represented by $H$. When $H$ is nonempty, start with that class and add the $\ell$ copies in a connected order. Each added tree differs from a previously inserted tree by one label and can contribute at most one new dimension. If $H$ is empty, start at one of the copies, which itself contributes no dimension, and add the remaining copies. Including the $c-1$ dimensions of the original choice at $v$ gives
\[
  \rho(G)\le \rho(H)+c+\ell-2+\kappa.
\]
Substituting in the potential gives
\begin{equation}
\label{eq:ordinary-balance}
 \Phi(G)-\Phi(D)-\mathbf 1_{\{h>0\}}\Phi(H)\ge 7\ell+w.
\end{equation}

In modes~A and~C, a head other than $v$ that has become forced in $D$ must have lost a usable arc; the same witness replacement used above implies that this head dominates $v$ in $D$. Among the tails of incoming labels of $v$, at most one distinct tail is the root or a head that has newly become forced. Indeed, if two such tails occurred, they would be ordered on the dominator chain of $v$, and the incoming arc from the earlier tail would give a route to $v$ avoiding the later one. The other eligible tails number at most $w$, since each is a head with at least two usable labels in $D$, distinct from $v$. With multiplicity at most two, $c-1\le 2(w+1)$ and hence $\rho(D)\le 3w+1$. In mode~B we have $c=2$ and $w=\rho(D)$. Thus \eqref{eq:ordinary-balance} pays, up to a fixed multiplicative constant, for $O(1+\ell+\rho(D))$ local work. In particular, the algorithm scans the $f$-rows rather than all of the $D$ traversal when $d$ is large relative to $\ell$. In mode~B and in a mode~C split whose extra root arc enters $R$, $d=\ell$, and a full scan of that traversal is also paid for.

\paragraph{Special branches.}
In the branch with a spare parent arc, write $b$ for the number of rows on the active $B$ side including the default row, and $r_1=d-b$ for the opposite active rows. Let $\rho(B)$ be the dimension of the $B$-arm instance with the other arm fixed to default. The auxiliary-point instance has $b+1$ trees and dimension $\rho(B)+1$. It is an actual coordinate restriction of $D$: its extra row is one of the $r_1$ opposite active rows. In particular its dimension is at most $\rho(D)$. Starting from the $B$ side and adding the opposite rows in a connected order shows that $\rho(D)\le \rho(B)+r_1$. Also $c-2\le r_1$, since all those spare labels occur at $v$ only on the opposite side.

Use the new last label $g$ to form the split, and denote its row count by $\ell(g)$. There are only the auxiliary-point recursive call and the optional $H(g)$ call; the opposite side of $D$ is constructed directly. Applying the dimension estimate for this split yields the balance
\begin{align*}
 &\Phi(G)-\Phi(\text{auxiliary-point instance})
       -\mathbf 1_{\{t(H(g))>0\}}\Phi(H(g))\\
 &\hspace{3em}\ge 8r_1+7\ell(g)-c-5+\rho(B)\\
 &\hspace{3em}\ge 7\bigl(r_1+\ell(g)-1\bigr)+\rho(B).
\end{align*}
Since $r_1,\ell(g)\ge 1$, this pays for the new chain traversal, the seam operations, and the required $O(\rho(D))$ local work, in addition to the scanning allowance below.

In the corresponding branch without a spare arc, the only recursive traversal is that of $D$, and $d\le t/2$. Its balance is at least $3t$, which pays for explicit rearrangement of the whole traversal. A terminal instance solved by direct construction has its full potential, at least $7t$, available.

\paragraph{Compression and products.}
Represent each tree by its labelled-arc incidence vector. The affine dimension of the tree set is exactly $\rho$. For the upper bound, in the coordinates of each nonroot head the sum is one, and unusable coordinates are zero. For the lower bound, project any spanning tree of the exchange graph onto the choices at a given head. Its changes connect all usable labels at that head, so their difference vectors span the full zero-sum space on that head. Difference vectors for different heads belong to disjoint coordinate blocks, giving the claimed dimension.

The canonical expansion of a compressed chain is affine: a deleted chain head copies the direction coordinates of the designated surviving right endpoint, deleted outlet or parallel-label coordinates are filled with zero, and fixed coordinates are filled with their prescribed constants. The unchanged coordinates recover the compressed vector, giving a left inverse. Thus the canonically expanded trees have affine dimension exactly the compressed $\rho$. The same argument applies to dropping parallel labels. On restoring $\Delta t$ additional trees, the dimension increases by at most $\Delta t$. The potential balance for these steps is therefore at least $7\Delta t$, paying for the local, output-sensitive expansion. Fixing one of two independent parallel labels halves the tree count, and the corresponding balance likewise pays for replay and for the extra scan of an already trimmed graph.

For a product with $k\ge2$ nontrivial factors of sizes $t_i\ge2$, the dimensions add, and $t=\prod_i t_i$. The balance is
\[
  8\left(t-\sum_i t_i\right)+k-1\ge t/4.
\]
For two factors of size two the lower bound is attained. For the other two-factor cases, $\sum_i t_i/t\le5/6$; for $k\ge3$, the ratio is at most $k/2^{k-1}$. The balance pays for the output-sized serpentine product and reindexing. The total balances telescope to at most $\Phi(G_{\mathrm{input}})=O(T)$.

\paragraph{The remaining linear scans.}
A genuine split scans its compressed graph only a constant number of times. When such a split produces a raw child, charge building the raw graph and the child's linear input costs (trimming, handling parallel labels, factoring, compressing, and arranging the endpoint arrays) to this split's graph-size scan. The sum of raw sizes produced at a split is linear in its own graph size; when preprocessing partitions an instance, the total input size of its pieces is likewise linear. The original raw input is charged separately as $O(n+m)$. Operations retaining both $t$ and $\rho$ are batched: deleting unusable arcs, contracting forced forests, and absorbing a single nontrivial factor do not give new scan levels. The mode conversions from C to A or B take only a constant number of passes. In mode A all dominator factors are found at once, and in mode B all cuts at unusable reference arcs are found at once. Thus there is no repeated same-dimension scan behind the preprocessing.

Every genuine child has strictly smaller $\rho$: $D$ loses a usable label, $H$ fixes the choice at $v$, the auxiliary-point graph is a coordinate restriction of $D$, and a nontrivial product factor loses the positive dimension of its other nontrivial factors. Nontrivial compression removes variable coordinates. The sum of the actual child tree counts never exceeds the parent count. For the special split in particular,
\[
 (b+1)+h(g)\le b+r_1+\ell(g)+h(g)=t
\]
with the empty-child convention. The same inequality is immediate for ordinary splits and count-reducing preprocessing, and follows from $t_i\ge2$ for a product. Therefore, for any fixed value $j$ of the splitting dimension, the corresponding split nodes form an antichain in the recursion tree, and the sum of their tree counts is at most $T$.

In modes A and C, let $C_0$ be a uniform constant in \eqref{eq:compressed-cubic-bound}. If $K\le2C_0(1+\rho(D))$, the scan is paid by the ordinary or special balance above. Otherwise $t\ge(K/(2C_0))^3$. Since $\rho\le K$ and $K\ge1$, this implies
\[
 K=O\!\left(\frac{t}{(1+\rho)^2}\right).
\]
Mode B obeys the same last estimate directly: $K=O(\log^2(2t))$ implies $K^3=O(t)$, again with $\rho\le K$. Summing these remaining scans on the dimension antichains costs
\[
 O\!\left(T\sum_{j\ge0}\frac{1}{(1+j)^2}\right)=O(T).
\]
Only the compressed graph size enters this calculation. In particular, the length of a large returned traversal is not charged again as a scan at each ancestor.

\paragraph{Output and model.}
First output the initial tree using the original arc labels. Then walk its event path from the first physical slot, outputting for each event its changed head, removed label, and inserted label. Chain compression and changes of root have already been undone, so each record represents a single legal same-head exchange. The output consists of one complete tree and exactly $T-1$ records. Together with the one-time collision-free numbering, the initial input work, the local operations, and the remaining scans, this gives deterministic $O(n+m+T)$ total time and $O(n+m+T)$ working words for the construction, on a RAM with word size $\Theta(\log(2+n+m+T))$. The algorithm is allowed to construct the event path before the first output. These statements do not imply linear preprocessing, input-sized working space, or a bound on delay including the wait for the initial tree, and they make no contest-performance guarantee.

\bibliographystyle{plain}
\bibliography{references}
\end{document}